\documentclass{amsart}%
\usepackage{amssymb}
\usepackage{amsfonts}
\usepackage{geometry}%
\usepackage{amsmath}%
\usepackage{graphicx}
\providecommand{\U}[1]{\protect\rule{.1in}{.1in}}
\newtheorem{theorem}{Theorem}
\theoremstyle{plain}
\newtheorem{acknowledgement}[theorem]{Acknowledgement}

\newtheorem{corollary}[theorem]{Corollary}

\newtheorem{definition}[theorem]{Definition}

\newtheorem{lemma}[theorem]{Lemma}

\newtheorem{problem}[theorem]{Problem}
\newtheorem{proposition}[theorem]{Proposition}
\newtheorem{remark}[theorem]{Remark}

\numberwithin{equation}{section}
\newcommand{\mathnf}{\mathrm}
\begin{document}
\title[Smooth Alpert frames]{Smooth Alpert frames for doubling measures}
\author[E. T. Sawyer]{Eric T. Sawyer$^{\dagger}$}
\address{Eric T. Sawyer, Department of Mathematics and Statistics\\
McMaster University\\
1280 Main Street West\\
Hamilton, Ontario L8S 4K1 Canada}
\email{sawyer@mcmaster.ca}
\author{Zhen Shuang}
\address{Zhen Shuang, Department of Mathematics and Statistics\\
McMaster University\\
1280 Main Street West\\
Hamilton, Ontario L8S 4K1 Canada}
\thanks{$\dagger$ Research supported in part by a grant from the National Science and
Engineering Research Council of Canada.}

\begin{abstract}
We construct frames for $L^{p}\left(  \mu\right)  $ consisting of smooth
compactly supported Alpert wavelets having a large number of vanishing moments
with respect to a doubling measure $\mu$ on $\mathbb{R}^{n}$, along with
derivative estimates adapted to their supports.

\end{abstract}
\maketitle
\tableofcontents

\section{Introduction}

For every $\kappa,n\in\mathbb{N}$, B. Alpert constructed in \cite{Alp},
$L^{2}$ wavelets supported on dyadic cubes $Q$, whose restrictions to the
dyadic children of $Q$ were polynomials of degree less than $\kappa$, and that
had vanishing moments up to order less than $\kappa$. In \cite{Saw13} the
first author constructed an $L^{p}\left(  \mathbb{R}^{n}\right)  $-frame
consisting of smoothed out versions of these wavelets for $1<p<\infty$. In
another direction, Rahm, Sawyer and Wick constructed weighted Alpert wavelets
on $L^{p}\left(  \mu\right)  $ for an arbitrary locally finite positive Borel
measure $\mu$ on $\mathbb{R}^{n}$. The purpose of this paper is to extend
these constructions to $L^{p}\left(  \mu\right)  $-frames of \emph{smooth}
weighted Alpert wavelets for an arbitrary doubling measure $\mu$ on
$\mathbb{R}^{n}$. These wavelets will have estimates adapted to the size of
the supporting cube, and will retain all of the properties of Alpert wavelets
including the frame property for $L^{p}\left(  \mu\right)  $, $1<p<\infty$.

The application of weighted Haar wavelet expansions has its roots in
connection with the $Tb$ theorem in \cite{DaJoSe} and \cite{CoJoSe}, and came
to fruition in treating the two weight norm inequality for the Hilbert
transform in \cite{NTV4}, \cite{Vol}, the two part paper \cite{LaSaShUr3}%
;\cite{Lac} and \cite{Hyt2}. Weighted Alpert expansions were then used to
obtain two weight norm inequalities for more general singular integrals with
doubling measures beginning with \cite{Saw6}, \cite{AlSaUr} and \cite{SaWi},
and continuing with many more papers including \cite{AlLuSa}. The smooth
Alpert wavelets for doubling measures constructed in this paper could find
applications in weighted norm inequalities for the Fourier transform and other
oscillatory integrals, and possibly to weighted inequalities for Fourier
extension in the plane as well, as the role played by Kakeya\ obstructions is
simplified in dimension two.

Here is our smooth compactly supported frame of wavelets for $L^{p}\left(
\mu\right)  $.

\begin{theorem}
\label{frame}Let $1<p<\infty$ and $\mu$ be a doubling measure on
$\mathbb{R}^{n}$, and let $n,\kappa\in\mathbb{N}$, and $\eta>0$ be
sufficiently small depending on $\mu$, $p$, $n$ and $\kappa$, and let
$\delta>0$ be the exponent as in Lemma \ref{ss:layers} below in connection
with doubling measures and halos. Then there are a bounded invertible linear
map $S_{\kappa,\eta}:L^{p}\left(  \mu\right)  \rightarrow L^{p}\left(
\mu\right)  $ satisfying%
\begin{equation}
\left\Vert \operatorname{Id}-S_{\kappa,\eta}\right\Vert _{L^{p}\left(
\mu\right)  \rightarrow L^{p}\left(  \mu\right)  }\leq C_{n,p}\eta
^{\frac{\delta}{2}}\ ,\label{little oh}%
\end{equation}
and `wavelets' $\left\{  h_{I;\kappa}^{\mu,a}\right\}  _{I\in\mathcal{D}%
,\ a\in\Gamma_{n}}$ and $\left\{  h_{I;\kappa}^{\mu,a,\eta}\right\}
_{I\in\mathcal{D},\ a\in\Gamma_{n}}$ (with $\Gamma_{n}$ a finite index set
depending only on $\kappa$ and $n$ since $\mu$ is doubling), and corresponding
projections and pseudoprojections $\left\{  \bigtriangleup_{I;\kappa}^{\mu
}\right\}  _{I\in\mathcal{D}}$ and $\left\{  \bigtriangleup_{I;\kappa}%
^{\mu,\eta}\right\}  _{I\in\mathcal{D}}$ defined by%
\[
\bigtriangleup_{I;\kappa}^{\mu}f\equiv\sum_{a\in\Gamma_{n}}\left\langle
f,h_{I;\kappa}^{\mu,a}\right\rangle _{\mu}h_{I;\kappa}^{\mu,a}\text{ and
}\bigtriangleup_{I;\kappa}^{\mu,\eta}f\equiv\sum_{a\in\Gamma_{n}}\left\langle
\left(  S_{\kappa,\eta}\right)  ^{-1}f,h_{I;\kappa}^{\mu,a}\right\rangle
_{\mu}h_{I;\kappa}^{\mu,a,\eta}\ ,
\]
satisfying

\begin{enumerate}
\item the standard properties,%
\begin{align}
\left\Vert h_{I;\kappa}^{\mu,a,\eta}\right\Vert _{L^{2}\left(  \mu\right)  }
& \approx\left\Vert h_{I;\kappa}^{\mu,a}\right\Vert _{L^{2}\left(  \mu\right)
}=1,\label{wavelet prop}\\
\operatorname*{Supp}h_{I;\kappa}^{\mu,a}  & \subset I\text{ and }%
\operatorname*{Supp}h_{I;\kappa}^{\mu,a,\eta}\subset\left(  1+2\eta\right)
I,\nonumber\\
\left\Vert \nabla^{m}h_{I;\kappa}^{\mu,a,\eta}\right\Vert _{\infty}  & \leq
C_{m}\left(  \frac{1}{\eta\ell\left(  I\right)  }\right)  ^{m}\frac{1}%
{\sqrt{\left\vert I\right\vert _{\mu}}},\ \ \ \ \ \text{for all }%
m\geq0,\nonumber\\
\int h_{I;\kappa}^{\mu,a}\left(  x\right)  x^{\alpha}d\mu\left(  x\right)   &
=\int h_{I;\kappa}^{\mu,a,\eta}\left(  x\right)  x^{\alpha}d\mu\left(
x\right)  =0,\ \ \ \ \ \text{for all }0\leq\left\vert \alpha\right\vert
<\kappa,\nonumber
\end{align}

\item and the decompositions and square function estimates,%
\begin{align}
& \ \ \ \ \ \ \ \ \ \ \ \ \ \ \ \ \ \ \ \ f=\sum_{I\in\mathcal{D},\ a\in
\Gamma_{n}}\bigtriangleup_{I;\kappa}^{\mu,a}f=\sum_{I\in\mathcal{D}%
,\ a\in\Gamma_{n}}\bigtriangleup_{I;\kappa}^{\mu,a,\eta}f,\ \ \ \ \ \text{for
}f\in L^{p}\left(  \mu\right)  \cap L^{2}\left(  \mu\right)  ,\label{squ est}%
\\
& \left\Vert \left(  \sum_{I\in\mathcal{D},\ a\in\Gamma_{n}}\left\vert
\bigtriangleup_{I;\kappa}^{\mu,a}f\right\vert ^{2}\right)  ^{\frac{1}{2}%
}\right\Vert _{L^{p}\left(  \mu\right)  }\approx\left\Vert \left(  \sum
_{I\in\mathcal{D},\ a\in\Gamma_{n}}\left\vert \bigtriangleup_{I;\kappa}%
^{\mu,a,\eta}f\right\vert ^{2}\right)  ^{\frac{1}{2}}\right\Vert
_{L^{p}\left(  \mu\right)  }\approx\left\Vert f\right\Vert _{L^{p}\left(
\mu\right)  },\ \ \ \ \ \text{for }f\in L^{p}\left(  \mu\right)  \cap
L^{2}\left(  \mu\right)  ,\nonumber
\end{align}

\item and for all $I\in\mathcal{D}$,%
\[
h_{I;\kappa}^{\mu,a,\eta}=h_{I;\kappa}^{\mu,a}-\mathbf{1}_{I}R_{I}%
^{a},\ \ \ \ \ \text{for }x\in\mathbb{R}^{n}\setminus\mathcal{H}_{\eta}\left(
I\right)  ,
\]
where $\mathcal{H}_{\eta}\left(  I\right)  $ is the $\eta$-halo of the
skeleton of $I$ defined in (\ref{ss:halo}) below, and $R_{I}^{a}$ a polynomial
of degree less than $\kappa$ and $\left\Vert R_{I}^{a}\right\Vert _{\infty
}\leq C\eta^{\delta}\left\vert I\right\vert _{\mu}^{-1/2}$,

\item and finally, the unsmoothed operators $\bigtriangleup_{I;\kappa}^{\mu}$
are self-adjoint orthogonal projections,%
\begin{equation}
\bigtriangleup_{I;\kappa}^{\mu}\bigtriangleup_{J;\kappa}^{\mu}=\left\{
\begin{array}
[c]{ccc}%
\bigtriangleup_{I;\kappa}^{\mu} & \text{ if } & I=J\\
0 & \text{ if } & I\not =J
\end{array}
\right.  .\label{ortho proj}%
\end{equation}

\end{enumerate}
\end{theorem}

Theorem \ref{frame} shows that the collection of `almost' $L^{2}$ projections
$\left\{  \bigtriangleup_{I;\kappa}^{\mu,\eta,a}\right\}  _{I\in
\mathcal{D},\ a\in\Gamma_{n}}$ is a `frame' for the Banach space $L^{p}\left(
\mu\right)  $, $1<p<\infty$. The case $\eta=0$ of (\ref{squ est}) was obtained
in the generality of doubling measures $\mu$ in \cite{SaWi}, and in
\cite{AlSaUr} for the case $p=2$.

The smoothed operators $\bigtriangleup_{I;\kappa}^{\mu,a,\eta}$ are neither
self-adjoint, projections nor orthogonal, but come close. Indeed, as shown in
part of Lemma \ref{smoothed proj}\ below,%
\begin{align*}
\left(  \bigtriangleup_{I;\kappa}^{\mu,a,\eta}\right)  ^{2}  & =a_{I;\kappa
}^{\mu,a,\eta}\bigtriangleup_{I;\kappa}^{\mu,a,\eta},\ \ \ \ \ \text{where
}a\in\Gamma_{n}\text{ and }a_{I;\kappa}^{\mu,a,\eta}\approx1,\\
\text{and }\left\Vert f\right\Vert _{L^{p}\left(  \mu\right)  }  &
\approx\left\Vert \left(  \sum_{I\in\mathcal{D},a\in\Gamma_{n}}\frac
{\left\vert \left\langle f,h_{I;\kappa}^{\mu,a,\eta}\right\rangle \right\vert
^{2}}{\left\vert I\right\vert _{\mu}}\mathbf{1}_{I}\right)  ^{\frac{1}{2}%
}\right\Vert _{L^{p}\left(  \mu\right)  }.
\end{align*}

Before proceeding with the details of smoothing the weighted Alpert wavelets
constructed in \cite{RaSaWi}, we briefly review the construction in
\cite{Saw13} of smooth Alpert wavelets in \emph{unweighted} $L^{p}\left(
\mathbb{R}^{n}\right)  $ spaces, in order to pinpoint the obstacle to a
straightforward generalization to doubling measures.

\begin{acknowledgement}
This paper was assisted by conversations with the AI agent Claude Opus 5.5.
After asking Claude to implement a reversal of `socks and shoes' in order to
\ extend \cite[Section 2]{Saw13} to doubling measures, in the unweighted
theorem in \cite[Section 2]{Saw13}, Claude responded with an argument that,
specialized to Lebesgue measure, also improves, simplifies and shortens the
argument in \cite{Saw13}. In particular, the moment vanishing parameter
$\kappa$ is no longer restricted to be larger than $\frac{n}{2}$, and the
separate surjectivity argument in \cite{Saw13} is not needed. (Claude also
pointed to a counting gap in Case A of the injectivity proof in \cite{Saw13}.)
All proofs have been checked by the authors as well.
\end{acknowledgement}

\section{Smooth Alpert frames in unweighted $L^{p}\left(  \mathbb{R}%
^{n}\right)  $ spaces}

Recall the Alpert projections $\left\{  \bigtriangleup_{Q;\kappa}\right\}
_{Q\in\mathcal{D}}$ and corresponding wavelets $\left\{  h_{Q;\kappa}%
^{a}\right\}  _{Q\in\mathcal{D},\ a\in\Gamma_{n}}$ of order $\kappa$ in
$\mathbb{R}^{n}$ that were constructed in B. Alpert \cite{Alp} - see also
\cite{RaSaWi} for an extension to locally finite positive Borel measures, and
for the terminology we use here. In fact, $\left\{  h_{Q;\kappa}^{a}\right\}
_{a\in\Gamma}$ is an orthonormal basis for the finite dimensional vector
subspace of $L^{2}$ that consists of linear combinations of the indicators
of\ the children $\mathfrak{C}\left(  Q\right)  $ of $Q$ multiplied by
polynomials of degree at most $\kappa-1$, and such that the linear
combinations have vanishing moments on the cube $Q$ up to order $\kappa-1$:%
\[
L_{Q;k}^{2}\equiv\left\{  f=%
{\displaystyle\sum\limits_{Q^{\prime}\in\mathfrak{C}\left(  Q\right)  }}
\mathbf{1}_{Q^{\prime}}p_{Q^{\prime};k}\left(  x\right)  :\int_{Q}f\left(
x\right)  x_{i}^{\ell}d\mu\left(  x\right)  =0,\ \ \ \text{for }0\leq\ell\leq
k-1\text{ and }1\leq i\leq n\right\}  ,
\]
where $p_{Q^{\prime};k}\left(  x\right)  =\sum_{\alpha\in\mathbb{Z}_{+}%
^{n}:\left\vert \alpha\right\vert \leq k-1\ }a_{Q^{\prime};\alpha}x^{\alpha}$
is a polynomial in $\mathbb{R}^{n}$ of degree $\left\vert \alpha\right\vert
=\alpha_{1}+...+\alpha_{n}$ at most $\kappa-1$, and $x^{\alpha}=x_{1}%
^{\alpha_{1}}x_{2}^{\alpha_{2}}...x_{n-1}^{\alpha_{n-1}}$. Let $d_{Q;\kappa
}\equiv\dim L_{Q;\kappa}^{2}$ be the dimension of the finite dimensional
linear space $L_{Q;\kappa}^{2}\left(  \mu\right)  $. Moreover, for each
$a\in\Gamma_{n}$, we may assume the wavelet $h_{Q;\kappa}^{a}$ is a
translation and dilation of the unit wavelet $h_{Q_{0};\kappa}^{a}$, where
$Q_{0}=\left[  0,1\right)  ^{n}$ is the unit cube in $\mathbb{R}^{n}$.

\subsection{Alpert square functions}

It is shown in \cite[Corollary 14]{SaWi}, even for doubling measures in place
of Lebesgue measure, that despite the failure of the $\kappa$-Alpert expansion
to be a martingale when $\kappa\geq2$, Burkholder's proof of the martingale
transform theorem nevertheless carries over to prove, along with Khintchine's
inequality, that the $L^{p}$ norm of the Alpert square function $\mathcal{S}f$
of $f$ is comparable to the $L^{p}$ norm of $f$, where%
\[
\mathcal{S}f\left(  x\right)  \equiv\left(  \sum_{Q\in\mathcal{D},\ a\in
\Gamma_{n}}\left\vert \bigtriangleup_{Q;\kappa}^{a}f\left(  x\right)
\right\vert ^{2}\right)  ^{\frac{1}{2}},\ \ \ \ \ x\in\mathbb{R}^{n}.
\]
Of course $\mathcal{S}f$ also depends on the grid $\mathcal{D}$ and $\kappa$,
but we suppress this in the notation. Moreover generally, define the
\emph{corona} square function
\[
\mathcal{S}_{\mathcal{F}}f\left(  x\right)  \equiv\left(  \sum_{F\in
\mathcal{F}}\left\vert \mathsf{P}_{\mathcal{C}_{F};\kappa}f\left(  x\right)
\right\vert ^{2}\right)  ^{\frac{1}{2}},
\]
where $\mathcal{F}$ is any subset of the grid $\mathcal{D}$, and $\left\{
\mathcal{C}_{F}\right\}  _{F\in\mathcal{F}}$ is the associated corona
decomposition with $\mathcal{C}_{F}$ consisting of those $I\in D$ for which
there is an $\mathcal{F}$-child $F^{\prime}$ of $F$ (i.e. a maximal strict
subcube of $F$ in $\mathcal{F}$) with $F^{\prime}\subsetneqq I\subset F$. The
following square function estimates were proved in \cite[Corollary 14]{SaWi},
even for doubling measures in place of Lebesgue measure.

\begin{theorem}
[Sawyer and Wick \cite{SaWi}]\label{Alpert square thm}For $n,\kappa
\in\mathbb{N}$ and $1<p<\infty$, we have%
\begin{equation}
\left\Vert \mathcal{S}f\right\Vert _{L^{p}\left(  \mathbb{R}^{n}\right)
}+\left\Vert \mathcal{S}_{\mathcal{F}}f\right\Vert _{L^{p}\left(
\mathbb{R}^{n}\right)  }\leq C_{p,n,\kappa}\left\Vert f\right\Vert
_{L^{p}\left(  \mathbb{R}^{n}\right)  }.\label{square}%
\end{equation}

\end{theorem}

\subsection{Smoothing the unweighted Alpert wavelets in \cite{Saw13}}

Given a small positive constant $\eta>0$, define a smooth approximate identity
by $\phi_{\eta}\left(  x\right)  \equiv\eta^{-n}\phi\left(  \frac{x}{\eta
}\right)  $ where $\phi\in C_{c}^{\infty}\left(  B_{\mathbb{R}^{n}}\left(
0,1\right)  \right)  $ has unit integral, $\int_{\mathbb{R}^{n}}\phi\left(
x\right)  dx=1$, and vanishing moments of \emph{positive} order less than
$\kappa$, i.e.
\begin{equation}
\int_{\mathbb{R}^{n}}\phi\left(  x\right)  x^{\gamma}dx=\delta_{\left\vert
\gamma\right\vert }^{0}=\left\{
\begin{array}
[c]{ccc}%
1 & \text{ if } & \left\vert \gamma\right\vert =0\\
0 & \text{ if } & 0<\left\vert \gamma\right\vert <\kappa
\end{array}
\right.  .\label{van pos}%
\end{equation}
In fact we may take for $\phi\left(  x\right)  $ a product function
$\phi\left(  x\right)  =\prod_{i=1}^{n}\varphi\left(  x_{i}\right)  $ where
$\varphi\in C_{c}^{\infty}\left(  \left(  -1,1\right)  \right)  $ satisfies%
\begin{equation}
\int_{\mathbb{R}}\varphi\left(  x\right)  x^{\gamma}dx=\left\{
\begin{array}
[c]{ccc}%
1 & \text{ if } & \gamma=0\\
0 & \text{ if } & 0<\gamma<\kappa
\end{array}
\right.  ,\ \ \ \ \ \text{for }1\leq i\leq n.\label{van pos 1}%
\end{equation}
One way to construct a function $\varphi$ satisfying (\ref{van pos 1}) used in
\cite{Saw13} is to pick $\chi\in C_{c}^{\infty}\left(  \left(  \frac{3}%
{4},1\right)  \right)  $ with $\int\chi\left(  y\right)  dy=1$, a large
$N\in\mathbb{N}$, and then for $\lambda\equiv\left(  \lambda_{1}%
,...,\lambda_{N}\right)  $ to define,%
\[
\varphi_{\lambda}\left(  x\right)  =\sum_{m=1}^{N}\lambda_{m}\chi\left(
2^{m}x\right)  .
\]

Then with the change of variable $y=2^{m}x$ we have,%
\[
\int\varphi_{\lambda}\left(  x\right)  x^{\gamma}dx=\sum_{m=1}^{N}\lambda
_{m}\int\chi\left(  2^{m}x\right)  x^{\gamma}dx=\sum_{m=1}^{N}\lambda
_{m}2^{-m\left(  \gamma+1\right)  }\int\chi\left(  y\right)  y^{\gamma
}dy=C_{\gamma}\sum_{m=1}^{N}\lambda_{m}2^{-m\left(  \gamma+1\right)  }.
\]
In order to achieve $\int\varphi_{\lambda}\left(  x\right)  x^{\gamma
}dx=\left\{
\begin{array}
[c]{ccc}%
1 & \text{ if } & \gamma=0\\
0 & \text{ if } & 0<\gamma<\kappa
\end{array}
\right.  $ we need to solve the linear system,%
\[
1=\sum_{m=1}^{N}\lambda_{m}2^{-m}\text{ and }0=\sum_{m=1}^{N}\lambda
_{m}2^{-m\left(  \gamma+1\right)  },\ \ \ \ \ \text{for }0<\gamma<\kappa,
\]
which in matrix form is%
\[
\mathbf{e}_{1}=M_{\kappa}\mathbf{\lambda\ .}\ \ \ \ \ \text{where }M_{\kappa
}\equiv\left[  2^{-m\ell}\right]  _{\substack{1\leq m\leq N \\1\leq\ell
\leq\kappa}}\ .
\]
We take $N\geq\kappa$ and observe that the square matrix $M_{\kappa}%
\equiv\left[  2^{-m\ell}\right]  _{\substack{1\leq m\leq\kappa\\1\leq\ell
\leq\kappa}}$ has nonzero determinant, in fact $\left\vert \det M_{\kappa
}\right\vert $ is bounded below by $2^{-\frac{\kappa^{2}\left(  \kappa
-1\right)  }{2}}$. Indeed, the square Vandermonde matrix%
\[
V\left(  x\right)  =V\left(  x_{1},x_{2},...,x_{n}\right)  \equiv\left[
\begin{array}
[c]{cccc}%
x_{1} & x_{1}^{2} & \cdots & x_{1}^{n}\\
x_{2} & x_{2}^{2} & \cdots & x_{2}^{n}\\
\vdots & \vdots & \ddots & \vdots\\
x_{n} & x_{n}^{2} & \cdots & x_{n}^{n}%
\end{array}
\right]
\]
has determinant $\det V\left(  x\right)  =%
{\displaystyle\prod\limits_{1\leq i<j\leq n}}
\left(  x_{j}-x_{i}\right)  $. Thus with $x\left(  \kappa\right)  =\left(
2^{-1},2^{-2},...,2^{-\kappa}\right)  \in\mathbb{R}^{\kappa}$, we have
$V\left(  x\left(  \kappa\right)  \right)  =\left[  2^{-m\ell}\right]
_{\substack{1\leq m\leq\kappa\\1\leq\ell\leq\kappa}}=M_{\kappa}$ and so%
\[
\left\vert \det M_{\kappa}\right\vert =%
{\displaystyle\prod\limits_{1\leq i<j\leq\kappa}}
\left\vert 2^{-j}-2^{-i}\right\vert \geq%
{\displaystyle\prod\limits_{1\leq i<j\leq\kappa}}
2^{-\kappa}=2^{-\kappa\frac{\kappa\left(  \kappa-1\right)  }{2}}.
\]
Thus we can find coefficients $\lambda\equiv\left(  \lambda_{1},...,\lambda
_{N}\right)  $ such that $\varphi=\varphi_{\lambda}$ satisfies
(\ref{van pos 1}).

In the spirit of symbol smoothing for pseudodifferential operators, the
\emph{smooth} Alpert `wavelets' were then defined in \cite{Saw13}\ by%
\[
h_{Q;\kappa}^{a,\eta}\equiv h_{Q;\kappa}^{a}\ast\phi_{\eta\ell\left(
Q\right)  }.
\]
We claim that $h_{Q;\kappa}^{a}$ and $h_{Q;\kappa}^{a,\eta}$ coincide away
from the $\eta$-neighbourhood (often referred to as a `halo')%
\begin{equation}
\mathcal{H}_{\eta}\left(  Q\right)  \equiv\left\{  x\in\mathbb{R}%
^{n}:\operatorname*{dist}\left(  x,S_{Q}\right)  <\eta\right\}
,\label{def halo}%
\end{equation}
of the skeleton $S_{Q}\equiv\bigcup_{Q^{\prime}\in\mathfrak{C}_{\mathcal{D}%
}\left(  Q\right)  }\partial Q^{\prime}$. Note that away from the skeleton,
the Alpert wavelet $h_{Q;\kappa}^{a}$ restricts to a polynomial of degree less
than $\kappa$ on each dyadic child of $Q$. We now show the same for smooth
Alpert wavelets away from the halo of the skeleton.

\begin{lemma}
With notation as above and $\phi$ satisfying (\ref{van pos}), we have%
\begin{equation}
h_{Q;\kappa}^{a}\left(  x\right)  =h_{Q;\kappa}^{a,\eta}\left(  x\right)
,\ \ \ \ \ x\in\mathbb{R}^{n}\setminus\mathcal{H}_{\eta}\left(  Q\right)
.\label{coin}%
\end{equation}

\end{lemma}

\begin{proof}
If $m_{\alpha}\left(  x\right)  \equiv x^{\alpha}=x_{1}^{\alpha_{1}}%
x_{2}^{\alpha_{2}}...x_{n}^{\alpha_{n}}$ is a multinomial, then%
\[
\left(  m_{\alpha}\ast\phi\right)  \left(  x\right)  =\sum_{0\leq\beta
\leq\alpha}\left(  c_{\alpha,\beta}\int y^{\alpha-\beta}\phi\left(  y\right)
dy\right)  x^{\beta}=x^{\alpha}=m_{\alpha}\left(  x\right)  ,
\]

which shows that (\ref{coin}) holds.
\end{proof}

Finally, we recall the crucial observation made in \cite{Saw13} that for
$0\leq\left\vert \beta\right\vert <\kappa$,%
\begin{align*}
& \int h_{Q;\kappa}^{a,\eta}\left(  x\right)  x^{\beta}dx=\int\phi_{\eta
\ell\left(  I\right)  }\ast h_{Q;\kappa}^{a}\left(  x\right)  x^{\beta}dx\\
& =\int\int\phi_{\eta\ell\left(  I\right)  }\left(  y\right)  h_{Q;\kappa}%
^{a}\left(  x-y\right)  x^{\beta}dx=\int\phi_{\eta\ell\left(  I\right)
}\left(  y\right)  \left\{  \int h_{Q;\kappa}^{a}\left(  x-y\right)  x^{\beta
}dx\right\}  dy\\
& =\int\phi_{\eta\ell\left(  I\right)  }\left(  y\right)  \left\{  \int
h_{Q;\kappa}^{a}\left(  x\right)  \left(  x+y\right)  ^{\beta}dx\right\}
dy=\int\phi_{\eta\ell\left(  I\right)  }\left(  y\right)  \left\{  0\right\}
dy=0,
\end{align*}
by translation invariance of Lebesgue measure.

\begin{problem}
[the obstacle to generalizing to doubling measures]This proof of moment
vanishing for the smoothed wavelets fails to carry over to smooth
\emph{weighted} Alpert wavelets $h_{Q;\kappa}^{\mu,a,\eta}$ defined by the
analogous convolution construction,%
\[
h_{Q;\kappa}^{\mu,a,\eta}\equiv h_{Q;\kappa}^{\mu,a}\ast\phi_{\eta\ell\left(
Q\right)  }\ .
\]
Indeed, we can begin in the same way with%
\begin{align*}
& \int h_{Q;\kappa}^{\mu,a,\eta}\left(  x\right)  x^{\beta}d\mu\left(
x\right)  =\int\phi_{\eta\ell\left(  I\right)  }\ast h_{Q;\kappa}^{\mu
,a}\left(  x\right)  x^{\beta}d\mu\left(  x\right) \\
& =\int\int\phi_{\eta\ell\left(  I\right)  }\left(  y\right)  h_{Q;\kappa
}^{\mu,a}\left(  x-y\right)  x^{\beta}d\mu\left(  x\right)  =\int\phi
_{\eta\ell\left(  I\right)  }\left(  y\right)  \left\{  \int h_{Q;\kappa}%
^{\mu,a}\left(  x-y\right)  x^{\beta}d\mu\left(  x\right)  \right\}  dy,
\end{align*}
but cannot now continue with the change of variable%
\[
\int\phi_{\eta\ell\left(  I\right)  }\left(  y\right)  \left\{  \int
h_{Q;\kappa}^{\mu,a}\left(  x-y\right)  x^{\beta}d\mu\left(  x\right)
\right\}  dy\overset{\text{(}x\rightarrow x+y\text{)}}{=}\int\phi_{\eta
\ell\left(  I\right)  }\left(  y\right)  \left\{  \int h_{Q;\kappa}^{\mu
,a}\left(  x\right)  \left(  x+y\right)  ^{\beta}d\mu\left(  x\right)
\right\}  dy,
\]
since the doubling measure $\mu$ is no longer translation invariant in
general. This obstruction is removed in the next section by switching the
order of `putting on socks and shoes'.
\end{problem}

\section{The construction for smoothing weighted Alpert wavelets and proof of
Theorem \ref{frame}}

Throughout this section $\mu$ is a doubling measure on $\mathbb{R}^{n}$ with
doubling constant $C_{\mathrm{doub}}$, i.e. $\left\vert 2Q\right\vert _{\mu
}\leq C_{\mathrm{doub}}\left\vert Q\right\vert _{\mu}$ for all cubes $Q$,
$\kappa\in\mathbb{N}$ is fixed, $\mathcal{D}$ is a fixed dyadic grid, and
$\phi\in C_{c}^{\infty}\left(  B\left(  0,1\right)  \right)  $ satisfies
(\ref{van pos}). We write $\mathfrak{C}\left(  Q\right)  $ for the $2^{n}$
dyadic children of $Q$,
\[
\mathcal{A}\equiv\left\{  \gamma\in\mathbb{Z}_{+}^{n}:\left\vert
\gamma\right\vert <\kappa\right\}  ,
\]
and we always take
\[
\eta=2^{-\beta}\text{ with }\beta\in\mathbb{N},\ \beta\geq
2,\ \ \ \ \ \text{and }\phi_{Q}\equiv\phi_{\eta\ell\left(  Q\right)
}\ \ \text{for }Q\in\mathcal{D}.
\]
Unless indicated otherwise, $C,c$ denote positive constants depending only on
$n,\kappa,C_{\mathrm{doub}}$ and $\phi$, and \emph{never} on $\eta$, the grid
$\mathcal{D}$, or the cubes involved; dependence on $p$ is indicated by a
subscript. Since the halo has to scale with the cube, we use the following
normalization of (\ref{def halo}): with the skeleton $S_{Q}\equiv
\bigcup_{Q^{\prime}\in\mathfrak{C}\left(  Q\right)  }\partial Q^{\prime}$,
\begin{equation}
\mathcal{H}_{s}\left(  Q\right)  \equiv\left\{  x\in\mathbb{R}^{n}%
:\operatorname*{dist}\left(  x,S_{Q}\right)  <s\ell\left(  Q\right)  \right\}
,\ \ \ \ \ s>0.\label{ss:halo}%
\end{equation}
Note that $\partial Q\subset S_{Q}$, so $\mathcal{H}_{s}\left(  Q\right)  $
contains a two sided neighbourhood of $\partial Q$.

\textbf{The plan.} The `socks and shoes' order is implemented as follows. Let
$V_{Q}$ be the space of piecewise polynomials $g=\sum_{Q^{\prime}%
\in\mathfrak{C}\left(  Q\right)  }\mathbf{1}_{Q^{\prime}}p_{Q^{\prime}}$ with
$\deg p_{Q^{\prime}}<\kappa$. We \textbf{first} smooth, i.e. pass to
$V_{Q}^{\eta}\equiv\left\{  g\ast\phi_{Q}:g\in V_{Q}\right\}  $, and
\textbf{then} impose the $\mu$-moment conditions on $V_{Q}^{\eta}$ itself.
This avoids the obstruction in the Problem above completely, since we never
need to move moments through a convolution. However, an arbitrary orthonormal
basis of the resulting space would be useless for the frame argument, which
requires the $a^{th}$ smooth wavelet to be close to the $a^{th}$ unsmoothed
wavelet $h_{Q;\kappa}^{\mu,a}$. So we choose the basis explicitly:
$h_{Q;\kappa}^{\mu,a,\eta}$ is the convolution $h_{Q;\kappa}^{\mu,a}\ast
\phi_{Q}$ minus a small correction term from $\operatorname*{Span}\left\{
\left(  \mathbf{1}_{Q}x^{\gamma}\right)  \ast\phi_{Q}\right\}  _{\gamma
\in\mathcal{A}}$ that restores the vanishing $\mu$-moments. For Lebesgue
measure the correction term vanishes, by the computation in \cite{Saw13}
recalled in Section 2, and the construction reduces to that of \cite{Saw13}.

The analytic engine replacing translation invariance is the fact that doubling
measures give small mass to thin layers around the boundaries of cubes (Lemma
\ref{ss:layers}). We then prove directly that $\left\Vert \operatorname{Id}%
-S_{\kappa,\eta}\right\Vert _{L^{p}\left(  \mu\right)  \rightarrow
L^{p}\left(  \mu\right)  }\leq C_{p}\eta^{\gamma_{p}}$ for every $1<p<\infty$
(Theorem \ref{ss:small}), from which invertibility and the frame properties
follow by a Neumann series. This bypasses the separate
injectivity/surjectivity arguments of \cite{Saw13}. The precise statement
proved is given in Theorem \ref{ss:main} at the end of this section.

\subsection{Facts about doubling measures}

\begin{lemma}
[thin layers]\label{ss:layers}There are $\delta\in\left(  0,1\right]  $ and
$C$, depending only on $n$ and $C_{\mathrm{doub}}$, such that for every cube
$Q$ and every $0<s\leq1$,%
\[
\left\vert \left\{  x\in Q:\operatorname*{dist}\left(  x,\partial Q\right)
<s\ell\left(  Q\right)  \right\}  \right\vert _{\mu}+\left\vert \left\{
x\notin Q:\operatorname*{dist}\left(  x,Q\right)  <s\ell\left(  Q\right)
\right\}  \right\vert _{\mu}\leq Cs^{\delta}\left\vert Q\right\vert _{\mu}\ .
\]

\end{lemma}

\begin{proof}
\emph{Inner layer.} We may assume $Q=\left[  0,\ell\right)  ^{n}$. For
$k\geq1$ partition $Q$ into the $2^{kn}$ half open subcubes of side
$s_{k}\equiv2^{-k}\ell$, let $\mathfrak{B}_{k}$ be those subcubes whose
closure meets $\partial Q$, and set $D_{k}\equiv\bigcup\mathfrak{B}_{k}$. If
$x\in Q$ and $\operatorname*{dist}\left(  x,\partial Q\right)  <s_{k}$, then
some coordinate satisfies $x_{i}<s_{k}$ or $x_{i}>\ell-s_{k}$, so the subcube
containing $x$ lies in $\mathfrak{B}_{k}$. Thus $\left\{  \operatorname*{dist}%
\left(  \cdot,\partial Q\right)  <s_{k}\right\}  \cap Q\subset D_{k}$, and
clearly $D_{k+1}\subset D_{k}$. Let $k\geq2$, so that $2s_{k}\leq\ell/2$. For
$K=\prod_{i}\left[  a_{i},a_{i}+s_{k}\right)  \in\mathfrak{B}_{k}$ define
$K^{\prime}\equiv K+s_{k}v$ where $v_{i}=1$ if $a_{i}=0$, $v_{i}=-1$ if
$a_{i}=\ell-s_{k}$, and $v_{i}=0$ otherwise. Then $K^{\prime}$ is a subcube of
the partition whose closure misses $\partial Q$, so $K^{\prime}\not \subset
D_{k}$, while its parent subcube of side $2s_{k}$ touches $\partial Q$, so
$K^{\prime}\subset D_{k-1}$. Hence $K^{\prime}\subset D_{k-1}\setminus D_{k}
$. Since $K\subset3K^{\prime}$ we have $\left\vert K\right\vert _{\mu}\leq
C_{\mathrm{doub}}^{2}\left\vert K^{\prime}\right\vert _{\mu}$, and the map
$K\rightarrow K^{\prime}$ is at most $3^{n}$-to-one. Therefore%
\[
\left\vert D_{k}\right\vert _{\mu}\leq\sum_{K\in\mathfrak{B}_{k}}\left\vert
K\right\vert _{\mu}\leq3^{n}C_{\mathrm{doub}}^{2}\left\vert D_{k-1}\setminus
D_{k}\right\vert _{\mu}=C_{1}\left(  \left\vert D_{k-1}\right\vert _{\mu
}-\left\vert D_{k}\right\vert _{\mu}\right)  ,
\]
i.e. $\left\vert D_{k}\right\vert _{\mu}\leq\lambda\left\vert D_{k-1}%
\right\vert _{\mu}$ with $\lambda\equiv\frac{C_{1}}{1+C_{1}}<1$. Iterating,
$\left\vert D_{k}\right\vert _{\mu}\leq\lambda^{k-1}\left\vert Q\right\vert
_{\mu}$ for $k\geq1$. Given $0<s\leq1$ choose $k\geq0$ with $2^{-k-1}%
<s\leq2^{-k}$. If $k\geq1$ the inner layer is contained in $D_{k}$ and has
measure at most $\lambda^{k-1}\left\vert Q\right\vert _{\mu}\leq\lambda
^{-2}\left(  2s\right)  ^{\delta}\left\vert Q\right\vert _{\mu}$ with
$\delta\equiv\min\left\{  1,\log_{2}\frac{1}{\lambda}\right\}  $; if $k=0$ the
bound is trivial.

\emph{Outer layer.} A point $x\notin Q$ with $\operatorname*{dist}\left(
x,Q\right)  <s\ell\left(  Q\right)  $ lies in one of the $3^{n}-1$ cubes
$\widetilde{Q}$ of side $\ell\left(  Q\right)  $ adjacent to $Q$, and since
any segment from $x$ to $Q$ leaves $\widetilde{Q}$, it lies in the inner layer
of $\widetilde{Q}$ of relative width $s$. Apply the inner estimate to each
$\widetilde{Q}$ and use $\left\vert \widetilde{Q}\right\vert _{\mu}%
\leq\left\vert 3Q\right\vert _{\mu}\leq C_{\mathrm{doub}}^{2}\left\vert
Q\right\vert _{\mu}$.
\end{proof}

\begin{corollary}
\label{ss:cor}

\begin{enumerate}
\item $\mu$ vanishes on every hyperplane, so in particular $\mu\left(
\partial Q\right)  =0$, and the conventions (open, closed, half open) for
cubes are immaterial for $\mu$.

\item For $Q\in\mathcal{D}$ and $0<s\leq s_{0}$ we have $\left\vert
\mathcal{H}_{s}\left(  Q\right)  \right\vert _{\mu}\leq C_{s_{0}}s^{\delta
}\left\vert Q\right\vert _{\mu}$.

\item For $Q^{\prime}\in\mathfrak{C}\left(  Q\right)  $ we have $\left\vert
Q^{\prime}\right\vert _{\mu}\leq\left(  1+C_{\mathrm{doub}}^{-2}\right)
^{-1}\left\vert Q\right\vert _{\mu}$, and consequently $\mu\left(
\mathbb{R}^{n}\right)  =\infty$.
\end{enumerate}
\end{corollary}

\begin{proof}
(1) Let $s\rightarrow0$ in Lemma \ref{ss:layers}; a hyperplane is a countable
union of faces of cubes. (2) For $s\leq\frac{1}{2}$, $\mathcal{H}_{s}\left(
Q\right)  $ is contained in the union over $Q^{\prime}\in\mathfrak{C}\left(
Q\right)  $ of the inner and outer layers of $Q^{\prime}$ of relative width
$2s$; apply Lemma \ref{ss:layers}. For $\frac{1}{2}<s\leq s_{0}$ use
$\mathcal{H}_{s}\left(  Q\right)  \subset\left(  1+2s_{0}\right)  Q$ and
doubling. (3) A sibling $Q^{\prime\prime}$ of $Q^{\prime}$ satisfies
$Q^{\prime}\subset3Q^{\prime\prime}$, so $\left\vert Q\right\vert _{\mu}%
\geq\left\vert Q^{\prime}\right\vert _{\mu}+\left\vert Q^{\prime\prime
}\right\vert _{\mu}\geq\left(  1+C_{\mathrm{doub}}^{-2}\right)  \left\vert
Q^{\prime}\right\vert _{\mu}$. Iterating along ancestors gives $\left\vert
\pi^{\left(  t\right)  }Q\right\vert _{\mu}\rightarrow\infty$.
\end{proof}

We will use the following separation property of dyadic grids repeatedly: the
vertices of all cubes in $\mathcal{D}$ of side at least $\ell$ lie in the
vertex lattice of the cubes of side $\ell$. Consequently,%
\begin{equation}
\text{if }\ell\leq\min\left\{  \ell\left(  J\right)  ,\ell\left(  K\right)
\right\}  \text{, }J,K\in\mathcal{D}\text{, and }E\subset\overline
{J},\ F\subset\overline{K}\text{ are closed faces with }E\cap F=\emptyset
\text{, then }\operatorname*{dist}\left(  E,F\right)  \geq\ell.\label{ss:sep}%
\end{equation}
Indeed disjoint closed boxes with vertices in a lattice of spacing $\ell$ are
separated by at least $\ell$ in some coordinate.

\begin{lemma}
[polynomials and doubling measures]\label{ss:poly}Let $\mathcal{P}_{\kappa}$
denote the polynomials of degree less than $\kappa$ on $\mathbb{R}^{n}$. For
every cube $Q$ and $P\in\mathcal{P}_{\kappa}$:

\begin{enumerate}
\item $\left\Vert P\right\Vert _{L^{\infty}\left(  3Q\right)  }\leq
C\left\Vert P\right\Vert _{L^{\infty}\left(  Q\right)  }$;

\item $\left\vert Q\right\vert _{\mu}\left\Vert P\right\Vert _{L^{\infty
}\left(  Q\right)  }\leq C\int_{Q}\left\vert P\right\vert d\mu$ and
$\left\vert Q\right\vert _{\mu}\left\Vert P\right\Vert _{L^{\infty}\left(
Q\right)  }^{2}\leq C\int_{Q}\left\vert P\right\vert ^{2}d\mu$;

\item if $Q\in\mathcal{D}$ and $g=\sum_{Q^{\prime}\in\mathfrak{C}\left(
Q\right)  }\mathbf{1}_{Q^{\prime}}p_{Q^{\prime}}\in V_{Q}$ satisfies
$\left\Vert g\right\Vert _{L^{2}\left(  \mu\right)  }\leq1$, then
$\max_{Q^{\prime}}\left\Vert p_{Q^{\prime}}\right\Vert _{L^{\infty}\left(
3Q^{\prime}\right)  }\leq C\left\vert Q\right\vert _{\mu}^{-1/2}$. In
particular $\left\Vert h_{Q;\kappa}^{\mu,a}\right\Vert _{\infty}\leq
C\left\vert Q\right\vert _{\mu}^{-1/2}$.
\end{enumerate}
\end{lemma}

\begin{proof}
(1) follows from scaling and equivalence of norms on $\mathcal{P}_{\kappa}$.
For (2), rescale $Q$ to $Q_{0}=\left[  -\frac{1}{2},\frac{1}{2}\right)  ^{n}$
and normalize $\left\Vert P\right\Vert _{L^{\infty}\left(  Q_{0}\right)  }=1$.
By equivalence of norms, $\left\Vert \nabla P\right\Vert _{L^{\infty}\left(
Q_{0}\right)  }\leq C_{0}$, so if $\left\vert P\left(  y_{0}\right)
\right\vert =1$ with $y_{0}\in\overline{Q_{0}}$, then $\left\vert P\right\vert
\geq\frac{1}{2}$ on a cube $K\subset Q_{0}$ of side $c_{0}=c_{0}\left(
n,\kappa\right)  $ having $y_{0}$ as a vertex. Scaling back, $\left\vert
P\right\vert \geq\frac{1}{2}\left\Vert P\right\Vert _{L^{\infty}\left(
Q\right)  }$ on a cube $K\subset Q$ with $\ell\left(  K\right)  =c_{0}%
\ell\left(  Q\right)  $, and $Q\subset\frac{2}{c_{0}}K$ so that $\left\vert
Q\right\vert _{\mu}\leq C\left\vert K\right\vert _{\mu}$ by doubling. Both
inequalities follow. (3) By (2), $\left\vert Q^{\prime}\right\vert _{\mu
}\left\Vert p_{Q^{\prime}}\right\Vert _{L^{\infty}\left(  Q^{\prime}\right)
}^{2}\leq C$, and $\left\vert Q\right\vert _{\mu}\leq\left\vert 4Q^{\prime
}\right\vert _{\mu}\leq C_{\mathrm{doub}}^{2}\left\vert Q^{\prime}\right\vert
_{\mu}$; then use (1).
\end{proof}

We use the maximal functions $M_{\mu}g\left(  x\right)  \equiv\sup_{Q\ni
x}\frac{1}{\left\vert Q\right\vert _{\mu}}\int_{Q}\left\vert g\right\vert
d\mu$ (supremum over cubes containing $x$) and $M_{\mu,r}g\equiv\left(
M_{\mu}\left\vert g\right\vert ^{r}\right)  ^{1/r}$. Since $\mu$ is doubling,
the Fefferman--Stein vector-valued inequality \cite{FeSt} holds for $M_{\mu}$
on $L^{p}\left(  \mu\right)  $, $1<p<\infty$ (see e.g. \cite{GrLiYa} for
spaces of homogeneous type), and hence for $1\leq r<\min\left\{  p,2\right\}
$,%
\begin{equation}
\left\Vert \left(  \sum_{j}\left(  M_{\mu,r}g_{j}\right)  ^{2}\right)
^{\frac{1}{2}}\right\Vert _{L^{p}\left(  \mu\right)  }\leq C_{p,r}\left\Vert
\left(  \sum_{j}\left\vert g_{j}\right\vert ^{2}\right)  ^{\frac{1}{2}%
}\right\Vert _{L^{p}\left(  \mu\right)  }.\label{ss:FS}%
\end{equation}
We also note that $\mathbf{1}_{\lambda I}\leq C_{\lambda}M_{\mu}\mathbf{1}%
_{I}$ for $\lambda\geq1$, by doubling.

\begin{lemma}
[Alpert square functions in $L^{p}\left(  \mu\right)  $]\label{ss:sqfn}For
$1<p<\infty$ and $f\in L^{p}\left(  \mu\right)  $,%
\[
\left\Vert f\right\Vert _{L^{p}\left(  \mu\right)  }\approx\left\Vert \left(
\sum_{Q\in\mathcal{D}}\sum_{a\in\Gamma_{n}}\frac{\left\vert \left\langle
f,h_{Q;\kappa}^{\mu,a}\right\rangle _{\mu}\right\vert ^{2}}{\left\vert
Q\right\vert _{\mu}}\mathbf{1}_{Q}\right)  ^{\frac{1}{2}}\right\Vert
_{L^{p}\left(  \mu\right)  },
\]
with constants depending only on $p,n,\kappa,C_{\mathrm{doub}}$, and the
Alpert expansion $f=\sum_{Q}\bigtriangleup_{Q;\kappa}^{\mu}f$ converges
unconditionally in $L^{p}\left(  \mu\right)  $.
\end{lemma}

\begin{proof}
By \cite[Corollary 14]{SaWi} (valid for doubling measures), $\left\Vert
f\right\Vert _{L^{p}\left(  \mu\right)  }\approx\left\Vert \left(  \sum
_{Q}\left\vert \bigtriangleup_{Q;\kappa}^{\mu}f\right\vert ^{2}\right)
^{1/2}\right\Vert _{L^{p}\left(  \mu\right)  }$; there is no polynomial term
since by Corollary \ref{ss:cor} (3) and Lemma \ref{ss:poly} (2) no nonzero
polynomial lies in $L^{2}\left(  \mu\right)  $. Write $c_{Q}\equiv\left(
\sum_{a}\left\vert \left\langle f,h_{Q;\kappa}^{\mu,a}\right\rangle
\right\vert ^{2}\right)  ^{1/2}=\left\Vert \bigtriangleup_{Q;\kappa}^{\mu
}f\right\Vert _{L^{2}\left(  \mu\right)  }$. Lemma \ref{ss:poly} (3) gives
$\left\vert \bigtriangleup_{Q;\kappa}^{\mu}f\right\vert \leq Cc_{Q}\left\vert
Q\right\vert _{\mu}^{-1/2}\mathbf{1}_{Q} $. Conversely, Lemma \ref{ss:poly}
(2) applied on each child gives $c_{Q}\leq\left\vert Q\right\vert _{\mu}%
^{1/2}\left\Vert \bigtriangleup_{Q;\kappa}^{\mu}f\right\Vert _{\infty}\leq
C\left\vert Q\right\vert _{\mu}^{-1/2}\int_{Q}\left\vert \bigtriangleup
_{Q;\kappa}^{\mu}f\right\vert d\mu$, so that $c_{Q}\left\vert Q\right\vert
_{\mu}^{-1/2}\mathbf{1}_{Q}\leq CM_{\mu}\left(  \bigtriangleup_{Q;\kappa}%
^{\mu}f\right)  $. Now apply (\ref{ss:FS}) with $r=1$. Unconditional
convergence follows from dominated convergence in the square function.
\end{proof}

\subsection{The construction: smoothing first, then fixing moments}

For $Q\in\mathcal{D}$ and $g=\sum_{Q^{\prime}\in\mathfrak{C}\left(  Q\right)
}\mathbf{1}_{Q^{\prime}}p_{Q^{\prime}}\in V_{Q}$ set $\left\Vert g\right\Vert
_{\infty}\equiv\max_{Q^{\prime}}\left\Vert p_{Q^{\prime}}\right\Vert
_{L^{\infty}\left(  Q^{\prime}\right)  }$, and let $m_{\gamma}^{Q}\left(
x\right)  \equiv\left(  \frac{x-c_{Q}}{\ell\left(  Q\right)  }\right)
^{\gamma}$, $\gamma\in\mathcal{A}$, be the normalized monomials. Define%
\begin{align*}
V_{Q}^{\eta}  & \equiv\left\{  g\ast\phi_{Q}:g\in V_{Q}\right\}
=\operatorname*{Span}\left\{  \left(  \mathbf{1}_{Q^{\prime}}x^{\beta}\right)
\ast\phi_{Q}:Q^{\prime}\in\mathfrak{C}\left(  Q\right)  ,\ \beta\in
\mathcal{A}\right\}  ,\\
L_{Q;\kappa}^{2,\eta}\left(  \mu\right)   & \equiv\left\{  F\in V_{Q}^{\eta
}:\int F\left(  x\right)  x^{\beta}d\mu\left(  x\right)  =0\text{ for all
}\beta\in\mathcal{A}\right\}  ,\\
W_{Q}^{\eta}  & \equiv\operatorname*{Span}\left\{  \left(  \mathbf{1}%
_{Q}m_{\gamma}^{Q}\right)  \ast\phi_{Q}:\gamma\in\mathcal{A}\right\}  \subset
V_{Q}^{\eta}.
\end{align*}
The space $L_{Q;\kappa}^{2,\eta}\left(  \mu\right)  $ is a smooth analogue of
the corresponding space used in \cite{RaSaWi},%
\begin{align*}
L_{Q;\kappa}^{2}\left(  \mu\right)   & \equiv\left\{  f=%
{\displaystyle\sum\limits_{Q^{\prime}\in\mathfrak{C}\left(  Q\right)  }}
\mathbf{1}_{Q^{\prime}}p_{Q^{\prime};\kappa}\left(  x\right)  :\int
_{Q}f\left(  x\right)  x^{\beta}d\mu\left(  x\right)  =0,\ \ \ \text{for
}0\leq\left\vert \beta\right\vert <\kappa\right\}  ,\\
\text{where }p_{Q^{\prime};\kappa}\left(  x\right)   & =\sum_{\beta
\in\mathbb{Z}_{+}^{n}:\left\vert \beta\right\vert \leq\kappa-1\ }a_{Q^{\prime
};\alpha}x^{\beta}\text{ is a polynomial in }\mathbb{R}^{n}\text{ of degree
}\left\vert \beta\right\vert =\beta_{1}+...+\beta_{n}<\kappa.
\end{align*}

\begin{lemma}
\label{ss:conv}Let $Q\in\mathcal{D}$ and $g\in V_{Q}$. Then $g\ast\phi_{Q}\in
C_{c}^{\infty}$ with $\operatorname*{Supp}\left(  g\ast\phi_{Q}\right)
\subset Q+B\left(  0,\eta\ell\left(  Q\right)  \right)  \subset\left(
1+2\eta\right)  Q$,
\[
g\ast\phi_{Q}=g\ \ \ \text{on }\mathbb{R}^{n}\setminus\mathcal{H}_{\eta
}\left(  Q\right)  ,\ \ \ \ \ \text{and}\ \ \ \ \ \left\Vert \partial^{\alpha
}\left(  g\ast\phi_{Q}\right)  \right\Vert _{\infty}\leq\left\Vert
\partial^{\alpha}\phi\right\Vert _{L^{1}}\left(  \eta\ell\left(  Q\right)
\right)  ^{-\left\vert \alpha\right\vert }\left\Vert g\right\Vert _{\infty}.
\]

\end{lemma}

\begin{proof}
Only the identity off the halo needs comment. If $x\notin\mathcal{H}_{\eta
}\left(  Q\right)  $, the ball $B\left(  x,\eta\ell\left(  Q\right)  \right)
$ misses $S_{Q}$, so being connected it lies in the interior of one child
$Q^{\prime}$ or in $\mathbb{R}^{n}\setminus\overline{Q}$. In the first case,
Taylor expanding $p_{Q^{\prime}}\left(  x-y\right)  $ in $y$ and using
(\ref{van pos}) (which is dilation invariant) gives $\left(  g\ast\phi
_{Q}\right)  \left(  x\right)  =\int p_{Q^{\prime}}\left(  x-y\right)
\phi_{Q}\left(  y\right)  dy=p_{Q^{\prime}}\left(  x\right)  $; in the second
case both sides vanish.
\end{proof}

\begin{lemma}
\label{ss:Vnorms}There is $\eta_{1}>0$ such that for $0<\eta\leq\eta_{1}$,
$Q\in\mathcal{D}$, $g\in V_{Q}$ and $F=g\ast\phi_{Q}$,%
\[
c\left\vert Q\right\vert _{\mu}\left\Vert g\right\Vert _{\infty}\leq
\int\left\vert F\right\vert d\mu,\ \ \ c\left\vert Q\right\vert _{\mu
}\left\Vert g\right\Vert _{\infty}^{2}\leq\int\left\vert F\right\vert ^{2}%
d\mu\leq C\left\vert Q\right\vert _{\mu}\left\Vert g\right\Vert _{\infty}%
^{2},\ \ \ \left\Vert F\right\Vert _{\infty}\leq C\left\Vert g\right\Vert
_{\infty}.
\]
In particular $g\mapsto g\ast\phi_{Q}$ is injective on $V_{Q}$, and every
$F\in V_{Q}^{\eta}$ satisfies $\left\Vert F\right\Vert _{\infty}\leq
C\left\vert Q\right\vert _{\mu}^{-1}\int\left\vert F\right\vert d\mu$ and
$\left\Vert F\right\Vert _{\infty}\leq C\left\vert Q\right\vert _{\mu}%
^{-1/2}\left\Vert F\right\Vert _{L^{2}\left(  \mu\right)  }$.
\end{lemma}

\begin{proof}
The upper bounds are immediate from Lemma \ref{ss:conv} and $\left\vert
2Q\right\vert _{\mu}\leq C_{\mathrm{doub}}\left\vert Q\right\vert _{\mu}$.
Choose $Q^{\prime}$ with $\left\Vert p_{Q^{\prime}}\right\Vert _{L^{\infty
}\left(  Q^{\prime}\right)  }=\left\Vert g\right\Vert _{\infty}$. Since
$F=p_{Q^{\prime}}$ on $Q^{\prime}\setminus\mathcal{H}_{\eta}\left(  Q\right)
$, Lemma \ref{ss:poly} (2) and Corollary \ref{ss:cor} (2) give%
\[
\int\left\vert F\right\vert d\mu\geq\int_{Q^{\prime}}\left\vert p_{Q^{\prime}%
}\right\vert d\mu-\left\Vert g\right\Vert _{\infty}\left\vert \mathcal{H}%
_{\eta}\left(  Q\right)  \right\vert _{\mu}\geq\left(  c\left\vert Q^{\prime
}\right\vert _{\mu}-C\eta^{\delta}\left\vert Q\right\vert _{\mu}\right)
\left\Vert g\right\Vert _{\infty}\geq\frac{c}{2}C_{\mathrm{doub}}%
^{-2}\left\vert Q\right\vert _{\mu}\left\Vert g\right\Vert _{\infty}%
\]
for $\eta\leq\eta_{1}$. The $L^{2}$ lower bound is identical.
\end{proof}

Recall that $\mathcal{A}=\left\{  \gamma\in\mathbb{Z}_{+}^{n}:\left\vert
\gamma\right\vert <\kappa\right\}  $.

\begin{lemma}
[moment correction]\label{ss:moment}Define the $\mathcal{A}\times\mathcal{A}$
matrix%
\[
A_{Q}^{\eta}\left(  \gamma,\alpha\right)  \equiv\frac{1}{\left\vert
Q\right\vert _{\mu}}\int\left(  \left(  \mathbf{1}_{Q}m_{\gamma}^{Q}\right)
\ast\phi_{Q}\right)  \left(  x\right)  m_{\alpha}^{Q}\left(  x\right)
d\mu\left(  x\right)  ,\ \ \ \ \ \text{for }\gamma,\alpha\in\mathcal{A}.
\]
There is $\eta_{2}>0$ such that for $0<\eta\leq\eta_{2}$ and all
$Q\in\mathcal{D}$, $A_{Q}^{\eta}$ is invertible with $\left\Vert \left(
A_{Q}^{\eta}\right)  ^{-1}\right\Vert \leq C$.
\end{lemma}

\begin{proof}
Let $A_{Q}^{0}\left(  \gamma,\alpha\right)  \equiv\frac{1}{\left\vert
Q\right\vert _{\mu}}\int_{Q}m_{\gamma}^{Q}m_{\alpha}^{Q}d\mu$. For $\xi
\in\mathbb{R}^{\mathcal{A}}$ and $P_{\xi}\equiv\sum_{\gamma}\xi_{\gamma
}m_{\gamma}^{Q}$, Lemma \ref{ss:poly} (2) gives $\xi^{\operatorname*{tr}}%
A_{Q}^{0}\xi=\frac{1}{\left\vert Q\right\vert _{\mu}}\int_{Q}\left\vert
P_{\xi}\right\vert ^{2}d\mu\geq c\left\Vert P_{\xi}\right\Vert _{L^{\infty
}\left(  Q\right)  }^{2}\geq c^{\prime}\left\vert \xi\right\vert ^{2}$, the
last step by equivalence of norms on $\mathcal{P}_{\kappa}$ after rescaling
$Q$ to the unit cube. By Lemma \ref{ss:conv}, $\left(  \mathbf{1}_{Q}%
m_{\gamma}^{Q}\right)  \ast\phi_{Q}-\mathbf{1}_{Q}m_{\gamma}^{Q}$ vanishes off
$\mathcal{H}_{\eta}\left(  Q\right)  $ and is bounded by $C$, and $\left\vert
m_{\alpha}^{Q}\right\vert \leq C$ on $2Q$. Hence $\left\vert A_{Q}^{\eta
}\left(  \gamma,\alpha\right)  -A_{Q}^{0}\left(  \gamma,\alpha\right)
\right\vert \leq C\left\vert \mathcal{H}_{\eta}\left(  Q\right)  \right\vert
_{\mu}/\left\vert Q\right\vert _{\mu}\leq C\eta^{\delta}$, so $\xi
^{\operatorname*{tr}}A_{Q}^{\eta}\xi\geq\frac{c^{\prime}}{2}\left\vert
\xi\right\vert ^{2}$ for $\eta$ small.
\end{proof}

\begin{definition}
[smooth weighted Alpert wavelets]\label{ss:def}For $0<\eta\leq\min\left\{
\eta_{1},\eta_{2}\right\}  $, $Q\in\mathcal{D}$ and $a\in\Gamma_{n}$, let
$\xi_{Q}^{a}\in\mathbb{R}^{\mathcal{A}}$ be the unique solution of%
\begin{equation}
\sum_{\gamma\in\mathcal{A}}\xi_{Q}^{a}\left(  \gamma\right)  A_{Q}^{\eta
}\left(  \gamma,\alpha\right)  =\frac{1}{\left\vert Q\right\vert _{\mu}%
^{\frac{1}{2}}}\int\left(  h_{Q;\kappa}^{\mu,a}\ast\phi_{Q}\right)  \left(
x\right)  m_{\alpha}^{Q}\left(  x\right)  d\mu\left(  x\right)
,\ \ \ \ \ \alpha\in\mathcal{A},\label{ss:xi}%
\end{equation}
and define%
\begin{equation}
h_{Q;\kappa}^{\mu,a,\eta}\equiv h_{Q;\kappa}^{\mu,a}\ast\phi_{Q}-\frac
{1}{\left\vert Q\right\vert _{\mu}^{\frac{1}{2}}}\sum_{\gamma\in\mathcal{A}%
}\xi_{Q}^{a}\left(  \gamma\right)  \left(  \mathbf{1}_{Q}m_{\gamma}%
^{Q}\right)  \ast\phi_{Q}\ ,\ \ \ \ \ d_{Q}^{a}\equiv h_{Q;\kappa}^{\mu
,a,\eta}-h_{Q;\kappa}^{\mu,a}.\label{ss:hdef}%
\end{equation}
We also set $R_{Q}^{a}\equiv\left\vert Q\right\vert _{\mu}^{-1/2}\sum_{\gamma
}\xi_{Q}^{a}\left(  \gamma\right)  m_{\gamma}^{Q}\in\mathcal{P}_{\kappa}$.
\end{definition}

\begin{proposition}
\label{ss:wavelet}For $0<\eta\leq\min\left\{  \eta_{1},\eta_{2}\right\}  $,
$Q\in\mathcal{D}$ and $a,b\in\Gamma_{n}$:

\begin{enumerate}
\item $h_{Q;\kappa}^{\mu,a,\eta}\in L_{Q;\kappa}^{2,\eta}\left(  \mu\right)
\cap C_{c}^{\infty}$, $\operatorname*{Supp}h_{Q;\kappa}^{\mu,a,\eta}\subset
Q+B\left(  0,\eta\ell\left(  Q\right)  \right)  \subset\left(  1+2\eta\right)
Q$;

\item $\int h_{Q;\kappa}^{\mu,a,\eta}\left(  x\right)  x^{\beta}d\mu\left(
x\right)  =0$ for all $\beta\in\mathcal{A}$;

\item $\left\vert \xi_{Q}^{a}\right\vert \leq C\eta^{\delta}$, and $\xi
_{Q}^{a}=0$ when $\mu$ is Lebesgue measure;

\item $\left\Vert \partial^{\alpha}h_{Q;\kappa}^{\mu,a,\eta}\right\Vert
_{\infty}\leq C_{\alpha}\left(  \eta\ell\left(  Q\right)  \right)
^{-\left\vert \alpha\right\vert }\left\vert Q\right\vert _{\mu}^{-1/2}$ for
every multiindex $\alpha$;

\item on $\mathbb{R}^{n}\setminus\mathcal{H}_{\eta}\left(  Q\right)  $ we have
$h_{Q;\kappa}^{\mu,a,\eta}=h_{Q;\kappa}^{\mu,a}-\mathbf{1}_{Q}R_{Q}^{a}$,
where $\left\Vert R_{Q}^{a}\right\Vert _{L^{\infty}\left(  3Q\right)  }\leq
C\eta^{\delta}\left\vert Q\right\vert _{\mu}^{-1/2}$. In particular, on
$Q^{\prime}\setminus\mathcal{H}_{\eta}\left(  Q\right)  $, $Q^{\prime}%
\in\mathfrak{C}\left(  Q\right)  $, $h_{Q;\kappa}^{\mu,a,\eta}$ coincides with
a polynomial of degree less than $\kappa$ (bounded by $C\left\vert
Q\right\vert _{\mu}^{-1/2}$ on $3Q^{\prime}$), and $h_{Q;\kappa}^{\mu,a,\eta
}=0$ off $Q\cup\mathcal{H}_{\eta}\left(  Q\right)  $;

\item $\left\vert d_{Q}^{a}\right\vert \leq C\left\vert Q\right\vert _{\mu
}^{-1/2}\left(  \mathbf{1}_{\mathcal{H}_{\eta}\left(  Q\right)  }+\eta
^{\delta}\mathbf{1}_{Q}\right)  $, $\left\Vert d_{Q}^{a}\right\Vert
_{L^{2}\left(  \mu\right)  }\leq C\eta^{\delta/2}$, and $\left\vert
\left\langle h_{Q;\kappa}^{\mu,a,\eta},h_{Q;\kappa}^{\mu,b,\eta}\right\rangle
_{\mu}-\delta_{a}^{b}\right\vert \leq C\eta^{\delta/2}$.
\end{enumerate}

\noindent Consequently, if $\eta$ is small enough, $\left\{  h_{Q;\kappa}%
^{\mu,a,\eta}\right\}  _{a\in\Gamma_{n}}$ is a basis of $L_{Q;\kappa}^{2,\eta
}\left(  \mu\right)  $, and $\dim L_{Q;\kappa}^{2,\eta}\left(  \mu\right)
=\dim L_{Q;\kappa}^{2}\left(  \mu\right)  =\left(  2^{n}-1\right)
\#\mathcal{A}$.
\end{proposition}

Note that the space $L_{Q;k}^{2}\left(  \mu\right)  $ can also be written as:

\begin{proof}
(2): By (\ref{ss:xi}), $\int h_{Q;\kappa}^{\mu,a,\eta}m_{\alpha}^{Q}d\mu
=\int\left(  h_{Q;\kappa}^{\mu,a}\ast\phi_{Q}\right)  m_{\alpha}^{Q}%
d\mu-\left\vert Q\right\vert _{\mu}^{1/2}\sum_{\gamma}\xi_{Q}^{a}\left(
\gamma\right)  A_{Q}^{\eta}\left(  \gamma,\alpha\right)  =0$, and
$\operatorname*{Span}\left\{  m_{\alpha}^{Q}\right\}  _{\alpha\in\mathcal{A}%
}=\mathcal{P}_{\kappa}$. Then (1) follows from (2) and Lemma \ref{ss:conv}.

(3): Since $h_{Q;\kappa}^{\mu,a}$ has vanishing $\mu$-moments, the right side
of (\ref{ss:xi}) equals $\left\vert Q\right\vert _{\mu}^{-1/2}\int\left(
h_{Q;\kappa}^{\mu,a}\ast\phi_{Q}-h_{Q;\kappa}^{\mu,a}\right)  m_{\alpha}%
^{Q}d\mu$. By Lemmas \ref{ss:conv} and \ref{ss:poly} (3), the integrand is
supported in $\mathcal{H}_{\eta}\left(  Q\right)  $ and bounded by
$C\left\vert Q\right\vert _{\mu}^{-1/2}$, so the right side is at most
$C\left\vert Q\right\vert _{\mu}^{-1}\left\vert \mathcal{H}_{\eta}\left(
Q\right)  \right\vert _{\mu}\leq C\eta^{\delta}$, and Lemma \ref{ss:moment}
gives $\left\vert \xi_{Q}^{a}\right\vert \leq C\eta^{\delta}$. For Lebesgue
measure the right side of (\ref{ss:xi}) vanishes by the translation invariance
computation at the end of Section 2.

(4) follows from Lemma \ref{ss:conv}, since $h_{Q;\kappa}^{\mu,a}\in V_{Q}$
with $\left\Vert h_{Q;\kappa}^{\mu,a}\right\Vert _{\infty}\leq C\left\vert
Q\right\vert _{\mu}^{-1/2}$ (Lemma \ref{ss:poly} (3)), $\mathbf{1}%
_{Q}m_{\gamma}^{Q}\in V_{Q}$ with $\left\Vert \mathbf{1}_{Q}m_{\gamma}%
^{Q}\right\Vert _{\infty}\leq C$, and (3).

(5) follows from Lemma \ref{ss:conv} applied to $h_{Q;\kappa}^{\mu,a}$ and to
each $\mathbf{1}_{Q}m_{\gamma}^{Q}$, together with (3) and Lemma \ref{ss:poly}.

(6): On $\mathcal{H}_{\eta}\left(  Q\right)  $ both $h_{Q;\kappa}^{\mu,a,\eta
}$ and $h_{Q;\kappa}^{\mu,a}$ are bounded by $C\left\vert Q\right\vert _{\mu
}^{-1/2}$, and off it $d_{Q}^{a}=-\mathbf{1}_{Q}R_{Q}^{a}$ by (5). Hence
$\left\Vert d_{Q}^{a}\right\Vert _{L^{2}\left(  \mu\right)  }^{2}\leq
C\left\vert Q\right\vert _{\mu}^{-1}\left(  \left\vert \mathcal{H}_{\eta
}\left(  Q\right)  \right\vert _{\mu}+\eta^{2\delta}\left\vert Q\right\vert
_{\mu}\right)  \leq C\eta^{\delta}$. The Gram estimate follows from
$\left\langle h_{Q;\kappa}^{\mu,a},h_{Q;\kappa}^{\mu,b}\right\rangle _{\mu
}=\delta_{a}^{b}$ and Cauchy--Schwarz.

Finally, by Lemma \ref{ss:Vnorms} $\dim V_{Q}^{\eta}=\dim V_{Q}=2^{n}%
\#\mathcal{A}$, and the moment map $F\mapsto\left(  \int Fm_{\alpha}^{Q}%
d\mu\right)  _{\alpha\in\mathcal{A}}$ maps $W_{Q}^{\eta}$ onto $\mathbb{R}%
^{\mathcal{A}}$ by Lemma \ref{ss:moment}. Hence $\dim L_{Q;\kappa}^{2,\eta
}\left(  \mu\right)  =\left(  2^{n}-1\right)  \#\mathcal{A}=\#\Gamma_{n}$
since for doubling $\mu$ every child is charged, and $\#\Gamma_{n}%
=d_{Q;\kappa}$ since $L_{Q;\kappa}^{2}\left(  \mu\right)  $ equals the
orthogonal complement in%
\begin{equation}
\mathnf{\operatorname*{Span}}\{\mathbf{1}_{Q^{\prime}}x^{\alpha}:Q^{\prime}%
\in\mathfrak{C}(Q),\left\vert Q^{\prime}\right\vert _{\mu}>0,\left\vert
\alpha\right\vert \leq\kappa-1\}\ominus\left(  \oplus_{\alpha:\left\vert
\alpha\right\vert \leq\kappa-1}\mathbf{1}_{Q}x^{\alpha}\right)
.\label{also written}%
\end{equation}
The $\#\Gamma_{n}$ functions $h_{Q;\kappa}^{\mu,a,\eta}$ have Gram matrix
$\operatorname{Id}+O\left(  \eta^{\delta/2}\right)  $, so they are linearly independent.
\end{proof}

\begin{remark}
\label{ss:GS}The family $\left\{  h_{Q;\kappa}^{\mu,a,\eta}\right\}  _{a}$ is
nearly, but not exactly, orthonormal. If an orthonormal basis of $L_{Q;\kappa
}^{2,\eta}\left(  \mu\right)  $ is desired, one may replace it by $\sum
_{b}\left(  G_{Q}^{-1/2}\right)  _{ab}h_{Q;\kappa}^{\mu,b,\eta}$, where
$G_{Q}$ is the Gram matrix. Since $G_{Q}^{-1/2}=\operatorname{Id}+O\left(
\eta^{\delta/2}\right)  $, all the estimates above and below persist, except
that in (5) the polynomial error term $R_{Q}^{a}$ becomes a piecewise
polynomial on the children of size $O\left(  \eta^{\delta/2}\right)
\left\vert Q\right\vert _{\mu}^{-1/2}$.
\end{remark}

\subsection{The matrix of $S_{\kappa,\eta}-\operatorname{Id}$}

For $f$ with only finitely many nonzero Alpert coefficients define%
\begin{equation}
S_{\kappa,\eta}f\equiv\sum_{I\in\mathcal{D}}\sum_{a\in\Gamma_{n}}\left\langle
f,h_{I;\kappa}^{\mu,a}\right\rangle _{\mu}h_{I;\kappa}^{\mu,a,\eta
},\ \ \ \text{so that}\ \ \ \left(  S_{\kappa,\eta}-\operatorname{Id}\right)
f=\sum_{I,a}\left\langle f,h_{I;\kappa}^{\mu,a}\right\rangle _{\mu}d_{I}%
^{a}.\label{ss:S}%
\end{equation}
Such $f$ are dense in every $L^{p}\left(  \mu\right)  $ by Lemma
\ref{ss:sqfn}. The Alpert coefficients of $\left(  S_{\kappa,\eta
}-\operatorname{Id}\right)  f$ are%
\[
\left\langle \left(  S_{\kappa,\eta}-\operatorname{Id}\right)  f,h_{Q;\kappa
}^{\mu,b}\right\rangle _{\mu}=\sum_{I,a}\left\langle f,h_{I;\kappa}^{\mu
,a}\right\rangle _{\mu}M_{QI}^{ab},\ \ \ \ \ M_{QI}^{ab}\equiv\left\langle
d_{I}^{a},h_{Q;\kappa}^{\mu,b}\right\rangle _{\mu},
\]
and we write $\left\vert M_{QI}\right\vert \equiv\max_{a,b}\left\vert
M_{QI}^{ab}\right\vert $. Note that $M_{QI}^{ab}=\left\langle h_{I;\kappa
}^{\mu,a,\eta},h_{Q;\kappa}^{\mu,b}\right\rangle _{\mu}$ for $Q\neq I$. For
$Q\in\mathcal{D}$ and $t\geq1$ let%
\[
\mathcal{T}\left(  Q\right)  \equiv\left\{  I\in\mathcal{D}:\ell\left(
I\right)  <\ell\left(  Q\right)  ,\ \overline{I}\cap S_{Q}\neq\emptyset
\right\}  ,\ \ \ \ \ \mathcal{T}_{t}\left(  Q\right)  \equiv\left\{
I\in\mathcal{T}\left(  Q\right)  :\ell\left(  I\right)  =2^{-t}\ell\left(
Q\right)  \right\}  .
\]
(These are the cubes touching the skeleton of $Q$, both from inside the
children and from outside $Q$; they play the role of $\operatorname*{Car}%
\left(  Q\right)  $ in \cite{Saw13}.)

\begin{lemma}
[geometry]\label{ss:geom}Let $I,Q\in\mathcal{D}$.

\begin{enumerate}
\item If $\ell\left(  I\right)  <\ell\left(  Q\right)  $ and $I\notin
\mathcal{T}\left(  Q\right)  $, then $I+B\left(  0,\eta\ell\left(  I\right)
\right)  $ is either contained in the interior of a child of $Q$ or disjoint
from $\overline{Q}$.

\item If $\ell\left(  Q\right)  <\ell\left(  I\right)  $, then $Q\cap
\mathcal{H}_{s}\left(  I\right)  \subset\left\{  x\in Q:\operatorname*{dist}%
\left(  x,\partial Q\right)  <s\ell\left(  I\right)  \right\}  $ for every
$s>0$.

\item Let $\ell\left(  Q\right)  <\ell\left(  I\right)  $ and $Q\cap
\mathcal{H}_{\eta}\left(  I\right)  \neq\emptyset$. If $\ell\left(  Q\right)
\leq\eta\ell\left(  I\right)  $ then $Q\subset\mathcal{H}_{\left(  1+\sqrt
{n}\right)  \eta}\left(  I\right)  $. If $\ell\left(  Q\right)  >\eta
\ell\left(  I\right)  $ then $\overline{Q}\cap S_{I}\neq\emptyset$, and then
also $Q\subset\mathcal{H}_{2\sqrt{n}\ell\left(  Q\right)  /\ell\left(
I\right)  }\left(  I\right)  $.

\item For $t\geq1$, $\bigcup\mathcal{T}_{t}\left(  Q\right)  \subset
3Q\cap\mathcal{H}_{2\sqrt{n}2^{-t}}\left(  Q\right)  $, hence $\sum
_{I\in\mathcal{T}_{t}\left(  Q\right)  }\left\vert I\right\vert _{\mu}\leq
C2^{-t\delta}\left\vert Q\right\vert _{\mu}$. For $t\geq0$ there are at most
$3^{n}$ cubes $I$ with $\ell\left(  I\right)  =2^{t}\ell\left(  Q\right)  $
and $\left(  I+B\left(  0,\eta\ell\left(  I\right)  \right)  \right)  \cap
Q\neq\emptyset$.
\end{enumerate}
\end{lemma}

\begin{proof}
(1) Since $\ell\left(  I\right)  \leq\ell\left(  Q^{\prime}\right)  $ for the
children $Q^{\prime}$, $I$ lies in a child $Q^{\prime}$ or outside $Q$. In the
first case $\overline{I}\cap\partial Q^{\prime}=\emptyset$, so
$\operatorname*{dist}\left(  I,\partial Q^{\prime}\right)  \geq\ell\left(
I\right)  >\eta\ell\left(  I\right)  $ by (\ref{ss:sep}). In the second case
$\overline{I}\cap\overline{Q}=\emptyset$ since $\partial Q\subset S_{Q}$, and
again $\operatorname*{dist}\left(  I,Q\right)  \geq\ell\left(  I\right)  $.
(2) The set $S_{I}$ lies in hyperplanes of the lattice of scale $\ell\left(
I\right)  /2\geq\ell\left(  Q\right)  $, which do not meet the interior of
$Q$; so any segment from $x\in Q$ to $S_{I}$ leaves $Q$, giving
$\operatorname*{dist}\left(  x,S_{I}\right)  \geq\operatorname*{dist}\left(
x,\partial Q\right)  $. (3) The first assertion holds since
$\operatorname*{diam}Q=\sqrt{n}\ell\left(  Q\right)  \leq\sqrt{n}\eta
\ell\left(  I\right)  $. For the second, if $\overline{Q}\cap S_{I}=\emptyset$
then (\ref{ss:sep}) gives $\operatorname*{dist}\left(  Q,S_{I}\right)
\geq\ell\left(  Q\right)  >\eta\ell\left(  I\right)  $, contradicting
$Q\cap\mathcal{H}_{\eta}\left(  I\right)  \neq\emptyset$; and then every point
of $Q$ is within $\sqrt{n}\ell\left(  Q\right)  $ of $S_{I}$. (4) Each
$I\in\mathcal{T}_{t}\left(  Q\right)  $ is within $\sqrt{n}\ell\left(
I\right)  $ of $S_{Q}$ and meets $\overline{Q}$; the measure bound follows
from Corollary \ref{ss:cor} (2) (with $s_{0}=2\sqrt{n}$) and disjointness. For
the count, such $I$ must equal or be adjacent to the ancestor of $Q$ of side
$2^{t}\ell\left(  Q\right)  $.
\end{proof}

\begin{lemma}
[matrix entries]\label{ss:entries}For $I,Q\in\mathcal{D}$ we have:

\begin{description}
\item[(D)] $\left\vert M_{II}\right\vert \leq C\eta^{\delta}$;

\item[(N)] if $\ell\left(  I\right)  =\ell\left(  Q\right)  $, $I\neq Q$:
$M_{QI}=0$ unless $\overline{I}\cap\overline{Q}\neq\emptyset$, and $\left\vert
M_{QI}\right\vert \leq C\eta^{\delta}$;

\item[(A)] if $\ell\left(  I\right)  <\ell\left(  Q\right)  $: $M_{QI}=0$
unless $I\in\mathcal{T}\left(  Q\right)  $, and $\left\vert M_{QI}\right\vert
\leq C\eta^{\delta}\left(  \frac{\left\vert I\right\vert _{\mu}}{\left\vert
Q\right\vert _{\mu}}\right)  ^{\frac{1}{2}}$;

\item[(B)] if $\ell\left(  Q\right)  \leq\eta\ell\left(  I\right)  $:
$M_{QI}=0$ unless $Q\cap\mathcal{H}_{\eta}\left(  I\right)  \neq\emptyset$,
and $\left\vert M_{QI}\right\vert \leq C\left(  \frac{\ell\left(  Q\right)
}{\eta\ell\left(  I\right)  }\right)  ^{\kappa}\left(  \frac{\left\vert
Q\right\vert _{\mu}}{\left\vert I\right\vert _{\mu}}\right)  ^{\frac{1}{2}}$;

\item[(C)] if $\eta\ell\left(  I\right)  <\ell\left(  Q\right)  <\ell\left(
I\right)  $: $M_{QI}=0$ unless $\overline{Q}\cap S_{I}\neq\emptyset$, and
$\left\vert M_{QI}\right\vert \leq C\left(  \frac{\eta\ell\left(  I\right)
}{\ell\left(  Q\right)  }\right)  ^{\delta}\left(  \frac{\left\vert
Q\right\vert _{\mu}}{\left\vert I\right\vert _{\mu}}\right)  ^{\frac{1}{2}}$.
\end{description}
\end{lemma}

\begin{proof}
We drop the indices $a,b$ and write $h_{I}=h_{I;\kappa}^{\mu,a}$, $h_{I}%
^{\eta}=h_{I;\kappa}^{\mu,a,\eta}$, $h_{Q}=h_{Q;\kappa}^{\mu,b}$. Recall
$\left\vert h_{I}^{\eta}\right\vert \leq C\left\vert I\right\vert _{\mu
}^{-1/2}$, $\left\vert h_{Q}\right\vert \leq C\left\vert Q\right\vert _{\mu
}^{-1/2}$, and denote by $O_{s}\left(  J\right)  \equiv\left\{  x\notin
J:\operatorname*{dist}\left(  x,J\right)  <s\ell\left(  J\right)  \right\}  $
the outer layer of a cube $J$.

(D) By Proposition \ref{ss:wavelet} (6), $\left\vert M_{II}\right\vert
\leq\int\left\vert d_{I}\right\vert \left\vert h_{I}\right\vert d\mu\leq
C\left\vert I\right\vert _{\mu}^{-1}\left(  \left\vert \mathcal{H}_{\eta
}\left(  I\right)  \right\vert _{\mu}+\eta^{\delta}\left\vert I\right\vert
_{\mu}\right)  \leq C\eta^{\delta}$.

(N) Here $M_{QI}=\int_{Q\cap O_{\eta}\left(  I\right)  }h_{I}^{\eta}h_{Q}d\mu
$, which vanishes unless $\overline{I}\cap\overline{Q}\neq\emptyset$, and
$Q\cap O_{\eta}\left(  I\right)  $ lies in the inner layer of $Q$ of relative
width $\eta$; so $\left\vert M_{QI}\right\vert \leq C\eta^{\delta}$ by Lemma
\ref{ss:layers} and doubling.

(A) If $I\notin\mathcal{T}\left(  Q\right)  $, Lemma \ref{ss:geom} (1) shows
that $h_{Q}$ is either a polynomial of degree less than $\kappa$ on
$\operatorname*{Supp}h_{I}^{\eta}$, or vanishes there, so $M_{QI}=0$ by
Proposition \ref{ss:wavelet} (2). Let $I\in\mathcal{T}\left(  Q\right)  $. If
$I\subset Q^{\prime}\in\mathfrak{C}\left(  Q\right)  $, let $p$ be the
polynomial with $h_{Q}=p$ on $Q^{\prime}$; then $\left\vert p\right\vert \leq
C\left\vert Q\right\vert _{\mu}^{-1/2}$ on $3Q^{\prime}\supset I+B\left(
0,\eta\ell\left(  I\right)  \right)  $, and%
\[
\left\vert M_{QI}\right\vert =\left\vert \left\langle h_{I}^{\eta}%
,h_{Q}-p\right\rangle _{\mu}\right\vert \leq\int_{O_{\eta}\left(  I\right)
}\left\vert h_{I}^{\eta}\right\vert \left\vert h_{Q}-p\right\vert d\mu\leq
C\left\vert I\right\vert _{\mu}^{-\frac{1}{2}}\left\vert Q\right\vert _{\mu
}^{-\frac{1}{2}}\left\vert O_{\eta}\left(  I\right)  \right\vert _{\mu}\leq
C\eta^{\delta}\left(  \frac{\left\vert I\right\vert _{\mu}}{\left\vert
Q\right\vert _{\mu}}\right)  ^{\frac{1}{2}},
\]
since $h_{Q}-p=0$ on $Q^{\prime}$ and $\operatorname*{Supp}h_{I}^{\eta
}\setminus Q^{\prime}\subset O_{\eta}\left(  I\right)  $. If $I\cap
Q=\emptyset$ the same bound holds with $p=0$.

(B) Since $\ell\left(  Q\right)  <\ell\left(  I\right)  /2$, $Q$ lies in a
child $I^{\prime}$ of $I$ or outside $I$. If $Q\cap\mathcal{H}_{\eta}\left(
I\right)  =\emptyset$, then $h_{I}^{\eta}$ is a polynomial of degree less than
$\kappa$ on $Q$ (or zero) by Proposition \ref{ss:wavelet} (5), so $M_{QI}=0$.
In general, let $T$ be the Taylor polynomial of $h_{I}^{\eta}$ of degree
$\kappa-1$ at $c_{Q}$. Proposition \ref{ss:wavelet} (4) gives $\left\vert
h_{I}^{\eta}-T\right\vert \leq C\left(  \eta\ell\left(  I\right)  \right)
^{-\kappa}\ell\left(  Q\right)  ^{\kappa}\left\vert I\right\vert _{\mu}%
^{-1/2}$ on $Q$, and $\left\langle T,h_{Q}\right\rangle _{\mu}=0$, so
$\left\vert M_{QI}\right\vert \leq\sup_{Q}\left\vert h_{I}^{\eta}-T\right\vert
\int_{Q}\left\vert h_{Q}\right\vert d\mu\leq C\left(  \frac{\ell\left(
Q\right)  }{\eta\ell\left(  I\right)  }\right)  ^{\kappa}\left\vert
I\right\vert _{\mu}^{-1/2}\left\vert Q\right\vert _{\mu}^{1/2}$.

(C) If $\overline{Q}\cap S_{I}=\emptyset$ then $Q\cap\mathcal{H}_{\eta}\left(
I\right)  =\emptyset$ by Lemma \ref{ss:geom} (3), and $M_{QI}=0$ as in (B).
Otherwise, let $P$ be the polynomial $h_{I}-R_{I}^{a}$ restricted to the child
$I^{\prime}\supset Q$ if $Q\subset I$, and $P=0$ if $Q\cap I=\emptyset$. By
Proposition \ref{ss:wavelet} (5), $h_{I}^{\eta}=P$ on $Q\setminus
\mathcal{H}_{\eta}\left(  I\right)  $ and $\left\vert P\right\vert \leq
C\left\vert I\right\vert _{\mu}^{-1/2}$ on $Q$. Since $\left\langle
P,h_{Q}\right\rangle _{\mu}=0$, Lemma \ref{ss:geom} (2) and Lemma
\ref{ss:layers} (with $s=\eta\ell\left(  I\right)  /\ell\left(  Q\right)  <1$)
give%
\[
\left\vert M_{QI}\right\vert =\left\vert \int_{Q\cap\mathcal{H}_{\eta}\left(
I\right)  }\left(  h_{I}^{\eta}-P\right)  h_{Q}d\mu\right\vert \leq
\frac{C\left\vert Q\cap\mathcal{H}_{\eta}\left(  I\right)  \right\vert _{\mu}%
}{\left\vert I\right\vert _{\mu}^{1/2}\left\vert Q\right\vert _{\mu}^{1/2}%
}\leq C\left(  \frac{\eta\ell\left(  I\right)  }{\ell\left(  Q\right)
}\right)  ^{\delta}\left(  \frac{\left\vert Q\right\vert _{\mu}}{\left\vert
I\right\vert _{\mu}}\right)  ^{\frac{1}{2}}.
\]

\end{proof}

\subsubsection{A halo square function}

The following is the weighted analogue of the Marcinkiewicz interpolation
lemma in \cite[Section 2]{Saw13}. Set%
\begin{equation}
\gamma_{p}\equiv\left\{
\begin{array}
[c]{ccc}%
\frac{\delta}{2\left(  p-1\right)  } & \text{ if } & 2\leq p<\infty\\
\frac{\delta\left(  p-1\right)  }{p\left(  3-p\right)  } & \text{ if } & 1<p<2
\end{array}
\right.  ,\ \ \ \ \ \text{so that }0<\gamma_{p}\leq\frac{\delta}%
{2}.\label{ss:gammap}%
\end{equation}

\begin{lemma}
\label{ss:halosq}Let $1<p<\infty$ and $s_{0}>0$. For $0<s\leq s_{0}$ and $f\in
L^{p}\left(  \mu\right)  $,%
\[
\left\Vert \left(  \sum_{I\in\mathcal{D}}\sum_{a\in\Gamma_{n}}\frac{\left\vert
\left\langle f,h_{I;\kappa}^{\mu,a}\right\rangle _{\mu}\right\vert ^{2}%
}{\left\vert I\right\vert _{\mu}}\mathbf{1}_{\mathcal{H}_{s}\left(  I\right)
}\right)  ^{\frac{1}{2}}\right\Vert _{L^{p}\left(  \mu\right)  }\leq
C_{p,s_{0}}s^{\gamma_{p}}\left\Vert f\right\Vert _{L^{p}\left(  \mu\right)  }.
\]

\end{lemma}

\begin{proof}
Consider the linear operator $T_{s}f\equiv\left(  \left\langle f,h_{I;\kappa
}^{\mu,a}\right\rangle _{\mu}\left\vert I\right\vert _{\mu}^{-1/2}%
\mathbf{1}_{\mathcal{H}_{s}\left(  I\right)  }\right)  _{\left(  I,a\right)
}$ with values in $L^{p}\left(  \mu;\ell^{2}\right)  $. On $L^{2}\left(
\mu\right)  $, orthonormality and Corollary \ref{ss:cor} (2) give%
\[
\left\Vert T_{s}f\right\Vert _{L^{2}\left(  \mu;\ell^{2}\right)  }^{2}%
=\sum_{I,a}\left\vert \left\langle f,h_{I;\kappa}^{\mu,a}\right\rangle _{\mu
}\right\vert ^{2}\frac{\left\vert \mathcal{H}_{s}\left(  I\right)  \right\vert
_{\mu}}{\left\vert I\right\vert _{\mu}}\leq C_{s_{0}}s^{\delta}\left\Vert
f\right\Vert _{L^{2}\left(  \mu\right)  }^{2}.
\]
On $L^{q}\left(  \mu\right)  $, $1<q<\infty$, we use $\mathbf{1}%
_{\mathcal{H}_{s}\left(  I\right)  }\leq\mathbf{1}_{\left(  1+2s_{0}\right)
I}\leq C_{s_{0}}M_{\mu}\mathbf{1}_{I}$, (\ref{ss:FS}) and Lemma \ref{ss:sqfn}
to get $\left\Vert T_{s}f\right\Vert _{L^{q}\left(  \mu;\ell^{2}\right)  }\leq
C_{q,s_{0}}\left\Vert f\right\Vert _{L^{q}\left(  \mu\right)  }$. The
Riesz--Thorin theorem for $\ell^{2}$-valued $L^{p}$ spaces, interpolating
between $2$ and $q=2p$ when $p>2$, and between $2$ and $q=\frac{1+p}{2}$ when
$p<2$, gives the bound $C\left(  s^{\delta/2}\right)  ^{1-\theta}$ with
$1-\theta=\frac{1}{p-1}$, respectively $1-\theta=\frac{2p-2}{p\left(
3-p\right)  }$, exactly as in \cite{Saw13}.
\end{proof}

\subsection{Smallness of $\operatorname{Id}-S_{\kappa,\eta}$ on $L^{p}\left(
\mu\right)  $}

\begin{theorem}
\label{ss:small}For $1<p<\infty$ there is $C_{p}$ such that for all
$\eta=2^{-\beta}\leq\min\left\{  \eta_{1},\eta_{2}\right\}  $ and all $f$ with
finitely many nonzero Alpert coefficients,%
\[
\left\Vert \left(  S_{\kappa,\eta}-\operatorname{Id}\right)  f\right\Vert
_{L^{p}\left(  \mu\right)  }\leq C_{p}\eta^{\gamma_{p}}\left\Vert f\right\Vert
_{L^{p}\left(  \mu\right)  }.
\]
Consequently $S_{\kappa,\eta}$ extends to a bounded operator on $L^{p}\left(
\mu\right)  $ with $\left\Vert \operatorname{Id}-S_{\kappa,\eta}\right\Vert
_{L^{p}\left(  \mu\right)  \rightarrow L^{p}\left(  \mu\right)  }\leq
C_{p}\eta^{\gamma_{p}}$; for $f\in L^{p}\left(  \mu\right)  $ the series
(\ref{ss:S}) converges unconditionally in $L^{p}\left(  \mu\right)  $ to
$S_{\kappa,\eta}f$, and the $L^{2}\left(  \mu\right)  $-adjoint satisfies
$\left\Vert \operatorname{Id}-S_{\kappa,\eta}^{\ast}\right\Vert _{L^{p}\left(
\mu\right)  \rightarrow L^{p}\left(  \mu\right)  }\leq C_{p^{\prime}}%
\eta^{\gamma_{p^{\prime}}}$.
\end{theorem}

\begin{proof}
Write $c_{I,a}\equiv\left\langle f,h_{I;\kappa}^{\mu,a}\right\rangle _{\mu}$
and $s_{I}\equiv\left\vert I\right\vert _{\mu}^{-1/2}\sum_{a}\left\vert
c_{I,a}\right\vert $, so that $\left\Vert \left(  \sum_{I}s_{I}^{2}%
\mathbf{1}_{I}\right)  ^{1/2}\right\Vert _{L^{p}\left(  \mu\right)  }\leq
C_{p}\left\Vert f\right\Vert _{L^{p}\left(  \mu\right)  }$ by Lemma
\ref{ss:sqfn}. By the same lemma applied to $\left(  S_{\kappa,\eta
}-\operatorname{Id}\right)  f$ (a finite sum),%
\begin{equation}
\left\Vert \left(  S_{\kappa,\eta}-\operatorname{Id}\right)  f\right\Vert
_{L^{p}\left(  \mu\right)  }\leq C_{p}\left\Vert \left(  \sum_{Q\in
\mathcal{D}}t_{Q}^{2}\mathbf{1}_{Q}\right)  ^{\frac{1}{2}}\right\Vert
_{L^{p}\left(  \mu\right)  },\ \ \ \ \ t_{Q}\equiv\sum_{I\in\mathcal{D}}%
K_{QI}\,s_{I},\ \ \ K_{QI}\equiv\left\vert M_{QI}\right\vert \left(
\frac{\left\vert I\right\vert _{\mu}}{\left\vert Q\right\vert _{\mu}}\right)
^{\frac{1}{2}}.\label{ss:tQ}%
\end{equation}
Every pair $\left(  Q,I\right)  $ falls into exactly one of the regimes (D),
(N), (A), (B), (C) of Lemma \ref{ss:entries}, and we split $t_{Q}\leq
t_{Q}^{D}+t_{Q}^{N}+t_{Q}^{A}+t_{Q}^{B}+t_{Q}^{C}$ accordingly. By Minkowski
it suffices to bound $\left\Vert \left(  \sum_{Q}\left(  t_{Q}^{X}\right)
^{2}\mathbf{1}_{Q}\right)  ^{1/2}\right\Vert _{L^{p}\left(  \mu\right)  }$ for
each $X$. We use $\ell\left(  Q\right)  =2^{-k\left(  Q\right)  }$ (after
normalizing the grid) and set $G_{j}\equiv\sum_{\ell\left(  I\right)  =2^{-j}%
}s_{I}\mathbf{1}_{I}$, so that $\sum_{j}G_{j}^{2}=\sum_{I}s_{I}^{2}%
\mathbf{1}_{I}$. For each $x$ and each $k$ there is exactly one $Q\ni x$ with
$k\left(  Q\right)  =k$.

\textbf{Regime (D).} $t_{Q}^{D}\leq C\eta^{\delta}s_{Q}$, giving the bound
$C_{p}\eta^{\delta}\left\Vert f\right\Vert _{L^{p}\left(  \mu\right)  }$.

\textbf{Regime (N).} Here $K_{QI}\leq C\eta^{\delta}$ for the at most
$3^{n}-1$ cubes $I$ adjacent to $Q$, and $\mathbf{1}_{Q}\leq\mathbf{1}%
_{3I}\leq CM_{\mu}\mathbf{1}_{I}$. Hence $\sum_{Q}\left(  t_{Q}^{N}\right)
^{2}\mathbf{1}_{Q}\leq C\eta^{2\delta}\sum_{I}s_{I}^{2}\left(  M_{\mu
}\mathbf{1}_{I}\right)  ^{2}$, and (\ref{ss:FS}) gives the bound $C_{p}%
\eta^{\delta}\left\Vert f\right\Vert _{L^{p}\left(  \mu\right)  }$.

\textbf{Regime (A).} Here $K_{QI}\leq C\eta^{\delta}\left\vert I\right\vert
_{\mu}/\left\vert Q\right\vert _{\mu}$ for $I\in\mathcal{T}\left(  Q\right)
$. Fix $1<r<\min\left\{  p,2\right\}  $. With $E_{t}\left(  Q\right)
\equiv\bigcup\mathcal{T}_{t}\left(  Q\right)  $, Lemma \ref{ss:geom} (4) and
H\"{o}lder's inequality give, for $x\in Q$,%
\begin{align*}
\sum_{I\in\mathcal{T}_{t}\left(  Q\right)  }K_{QI}s_{I}  & \leq\frac
{C\eta^{\delta}}{\left\vert Q\right\vert _{\mu}}\int_{E_{t}\left(  Q\right)
}G_{k\left(  Q\right)  +t}\,d\mu\leq C\eta^{\delta}\left(  \frac{\left\vert
E_{t}\left(  Q\right)  \right\vert _{\mu}}{\left\vert Q\right\vert _{\mu}%
}\right)  ^{\frac{1}{r^{\prime}}}\left(  \frac{1}{\left\vert Q\right\vert
_{\mu}}\int_{3Q}G_{k\left(  Q\right)  +t}^{r}d\mu\right)  ^{\frac{1}{r}}\\
& \leq C\eta^{\delta}2^{-t\delta/r^{\prime}}M_{\mu,r}G_{k\left(  Q\right)
+t}\left(  x\right)  .
\end{align*}
Summing over $t\geq1$ and using Minkowski's inequality in $\ell^{2}$,%
\[
\left(  \sum_{Q}\left(  t_{Q}^{A}\right)  ^{2}\mathbf{1}_{Q}\left(  x\right)
\right)  ^{\frac{1}{2}}\leq C\eta^{\delta}\sum_{t\geq1}2^{-t\delta/r^{\prime}%
}\left(  \sum_{k}\left(  M_{\mu,r}G_{k+t}\left(  x\right)  \right)
^{2}\right)  ^{\frac{1}{2}},
\]
and (\ref{ss:FS}) yields the bound $C_{p}\eta^{\delta}\left\Vert \left(
\sum_{I}s_{I}^{2}\mathbf{1}_{I}\right)  ^{1/2}\right\Vert _{L^{p}\left(
\mu\right)  }\leq C_{p}\eta^{\delta}\left\Vert f\right\Vert _{L^{p}\left(
\mu\right)  }$.

\textbf{Regime (B).} Here $\ell\left(  I\right)  =2^{t}\ell\left(  Q\right)  $
with $t\geq\beta$, and $K_{QI}\leq C2^{\left(  \beta-t\right)  \kappa}$ for
the at most $3^{n}$ cubes $I\in\mathfrak{B}_{t}\left(  Q\right)
\equiv\left\{  I:\ell\left(  I\right)  =2^{t}\ell\left(  Q\right)
,\ Q\cap\mathcal{H}_{\eta}\left(  I\right)  \neq\emptyset\right\}  $ (Lemma
\ref{ss:geom} (4)). By Lemma \ref{ss:geom} (3), $\mathbf{1}_{Q}\leq
\mathbf{1}_{\mathcal{H}^{\prime}\left(  I\right)  }$ for such $I$, where
$\mathcal{H}^{\prime}\left(  I\right)  \equiv\mathcal{H}_{\left(  1+\sqrt
{n}\right)  \eta}\left(  I\right)  $. By Cauchy--Schwarz and $\sum_{t\geq
\beta}2^{\left(  \beta-t\right)  \kappa}\leq2$,%
\[
\left(  t_{Q}^{B}\right)  ^{2}\mathbf{1}_{Q}\left(  x\right)  \leq
C\sum_{t\geq\beta}2^{\left(  \beta-t\right)  \kappa}\sum_{I\in\mathfrak{B}%
_{t}\left(  Q\right)  }s_{I}^{2}\mathbf{1}_{\mathcal{H}^{\prime}\left(
I\right)  }\left(  x\right)  \mathbf{1}_{Q}\left(  x\right)  .
\]
For fixed $x$ and $I$, at most one $Q\ni x$ has $\ell\left(  Q\right)
=2^{-t}\ell\left(  I\right)  $, so $\sum_{Q}\left(  t_{Q}^{B}\right)
^{2}\mathbf{1}_{Q}\leq C\sum_{I}s_{I}^{2}\mathbf{1}_{\mathcal{H}^{\prime
}\left(  I\right)  }$, and Lemma \ref{ss:halosq} (with $s=\left(  1+\sqrt
{n}\right)  \eta$) gives the bound $C_{p}\eta^{\gamma_{p}}\left\Vert
f\right\Vert _{L^{p}\left(  \mu\right)  }$.

\textbf{Regime (C).} Here $\ell\left(  I\right)  =2^{t}\ell\left(  Q\right)  $
with $1\leq t<\beta$, and $K_{QI}\leq C\left(  2^{t}\eta\right)  ^{\delta}$
for the at most $3^{n}$ cubes $I$ with $\overline{Q}\cap S_{I}\neq\emptyset$,
for which $\mathbf{1}_{Q}\leq\mathbf{1}_{\mathcal{H}_{2\sqrt{n}2^{-t}}\left(
I\right)  }$ by Lemma \ref{ss:geom} (3). Minkowski in $t$ and the same
counting as in (B) give%
\[
\left(  \sum_{Q}\left(  t_{Q}^{C}\right)  ^{2}\mathbf{1}_{Q}\right)
^{\frac{1}{2}}\leq C\sum_{t=1}^{\beta-1}\left(  2^{t}\eta\right)  ^{\delta
}\left(  \sum_{I}s_{I}^{2}\mathbf{1}_{\mathcal{H}_{2\sqrt{n}2^{-t}}\left(
I\right)  }\right)  ^{\frac{1}{2}},
\]
and Lemma \ref{ss:halosq} (with $s=2\sqrt{n}2^{-t}\leq s_{0}=\sqrt{n}$) gives
the bound%
\[
C_{p}\sum_{t=1}^{\beta-1}\left(  2^{t}\eta\right)  ^{\delta}2^{-t\gamma_{p}%
}\left\Vert f\right\Vert _{L^{p}\left(  \mu\right)  }=C_{p}\eta^{\delta}%
\sum_{t=1}^{\beta-1}2^{t\left(  \delta-\gamma_{p}\right)  }\left\Vert
f\right\Vert _{L^{p}\left(  \mu\right)  }\leq C_{p}\eta^{\gamma_{p}}\left\Vert
f\right\Vert _{L^{p}\left(  \mu\right)  },
\]
since $\delta-\gamma_{p}\geq\delta/2>0$ and $2^{\beta}=\eta^{-1}$.

Adding the five regimes proves the inequality. The remaining assertions follow
by density, by Lemma \ref{ss:sqfn} (partial sums of (\ref{ss:S}) are
$S_{\kappa,\eta}$ applied to partial sums of the Alpert expansion), and by duality.
\end{proof}

\begin{remark}
\label{ss:compare}The argument for regime (A) (H\"{o}lder's inequality with
$r<\min\left\{  p,2\right\}  $ inside the average, followed by the
Fefferman--Stein inequality for $M_{\mu,r}$) works for all $1<p<\infty$ at
once, and also covers the cubes touching the \emph{interior} skeleton of $Q$.
Specialized to Lebesgue measure ($\delta=1$), it gives an alternative
treatment of the terms $A\left(  Q\right)  $ and $C\left(  Q\right)  $ in the
proof of the injectivity proposition in \cite{Saw13}. Since we bound
$\operatorname{Id}-S_{\kappa,\eta}$ directly on every $L^{p}\left(
\mu\right)  $, no separate surjectivity argument is needed: Theorem
\ref{ss:small} for $p^{\prime}$ is the dual statement.
\end{remark}

\subsection{Completion of the proof}

\begin{theorem}
[precise form of Theorem \ref{frame}]\label{ss:main}Let $\mu$ be doubling on
$\mathbb{R}^{n}$, $\kappa\in\mathbb{N}$, $\mathcal{D}$ a dyadic grid and
$1<p<\infty$. There is $\eta_{0}=\eta_{0}\left(  p,n,\kappa,C_{\mathrm{doub}%
},\phi\right)  >0$ such that for $\eta=2^{-\beta}\leq\eta_{0}$ the wavelets of
Definition \ref{ss:def} satisfy Proposition \ref{ss:wavelet}, and:

\begin{enumerate}
\item $S_{\kappa,\eta}$ is bounded and invertible on $L^{p}\left(  \mu\right)
$ and on $L^{2}\left(  \mu\right)  $, with $\left\Vert \operatorname{Id}%
-S_{\kappa,\eta}\right\Vert _{L^{p}\left(  \mu\right)  \rightarrow
L^{p}\left(  \mu\right)  }\leq C_{p}\eta^{\gamma_{p}}\leq\frac{1}{2}$;

\item with $\bigtriangleup_{I;\kappa}^{\mu,\eta}f\equiv\sum_{a\in\Gamma_{n}%
}\left\langle S_{\kappa,\eta}^{-1}f,h_{I;\kappa}^{\mu,a}\right\rangle _{\mu
}h_{I;\kappa}^{\mu,a,\eta}$ we have $f=\sum_{I\in\mathcal{D}}\bigtriangleup
_{I;\kappa}^{\mu,\eta}f$ with unconditional convergence in $L^{p}\left(
\mu\right)  $, for all $f\in L^{p}\left(  \mu\right)  $;

\item for $f\in L^{p}\left(  \mu\right)  $,%
\[
\left\Vert \left(  \sum_{I\in\mathcal{D}}\left\vert \bigtriangleup_{I;\kappa
}^{\mu,\eta}f\right\vert ^{2}\right)  ^{\frac{1}{2}}\right\Vert _{L^{p}\left(
\mu\right)  }\approx\left\Vert \left(  \sum_{I\in\mathcal{D}}\left\vert
\bigtriangleup_{I;\kappa}^{\mu}f\right\vert ^{2}\right)  ^{\frac{1}{2}%
}\right\Vert _{L^{p}\left(  \mu\right)  }\approx\left\Vert f\right\Vert
_{L^{p}\left(  \mu\right)  }\approx\left\Vert \left(  \sum_{I\in\mathcal{D}%
}\sum_{a\in\Gamma_{n}}\frac{\left\vert \left\langle f,h_{I;\kappa}^{\mu
,a,\eta}\right\rangle _{\mu}\right\vert ^{2}}{\left\vert I\right\vert _{\mu}%
}\mathbf{1}_{I}\right)  ^{\frac{1}{2}}\right\Vert _{L^{p}\left(  \mu\right)
};
\]

\item the unsmoothed $\bigtriangleup_{I;\kappa}^{\mu}$ are the orthogonal
projections of \cite{RaSaWi}, so (\ref{ortho proj}) holds.
\end{enumerate}
\end{theorem}

\begin{proof}
Choose $\eta_{0}\leq\min\left\{  \eta_{1},\eta_{2}\right\}  $ so small that
$C_{q}\eta_{0}^{\gamma_{q}}\leq\frac{1}{2}$ for $q\in\left\{  2,p,p^{\prime
}\right\}  $ in Theorem \ref{ss:small}. Then (1) follows from the Neumann
series $S_{\kappa,\eta}^{-1}=\sum_{m\geq0}\left(  \operatorname{Id}%
-S_{\kappa,\eta}\right)  ^{m}$, which converges in both $L^{p}\left(
\mu\right)  $ and $L^{2}\left(  \mu\right)  $ and gives consistent inverses on
$L^{2}\cap L^{p}$, with $\left\Vert S_{\kappa,\eta}^{-1}\right\Vert \leq2$.
For (2), apply Theorem \ref{ss:small} (unconditional convergence of
(\ref{ss:S})) to $S_{\kappa,\eta}^{-1}f$: $f=S_{\kappa,\eta}S_{\kappa,\eta
}^{-1}f=\sum_{I}\bigtriangleup_{I;\kappa}^{\mu,\eta}f$.

(3) Fix $I$ and put $b_{a}\equiv\left\langle S_{\kappa,\eta}^{-1}%
f,h_{I;\kappa}^{\mu,a}\right\rangle _{\mu}$ and $\beta_{I}\equiv\left(
\sum_{a}\left\vert b_{a}\right\vert ^{2}\right)  ^{1/2}$, so that
$F\equiv\bigtriangleup_{I;\kappa}^{\mu,\eta}f=\sum_{a}b_{a}h_{I;\kappa}%
^{\mu,a,\eta}\in V_{I}^{\eta}$ is supported in $2I$. By Proposition
\ref{ss:wavelet}, $\left\vert F\right\vert \leq C\beta_{I}\left\vert
I\right\vert _{\mu}^{-1/2}\mathbf{1}_{2I}\leq C\beta_{I}\left\vert
I\right\vert _{\mu}^{-1/2}M_{\mu}\mathbf{1}_{I}$. Conversely, the Gram
estimate in Proposition \ref{ss:wavelet} (6) and Lemma \ref{ss:Vnorms} give
$\beta_{I}\leq C\left\Vert F\right\Vert _{L^{2}\left(  \mu\right)  }\leq
C\left\vert I\right\vert _{\mu}^{1/2}\left\Vert F\right\Vert _{\infty}\leq
C\left\vert I\right\vert _{\mu}^{-1/2}\int_{2I}\left\vert F\right\vert d\mu$,
i.e. $\beta_{I}\left\vert I\right\vert _{\mu}^{-1/2}\mathbf{1}_{I}\leq
CM_{\mu}F$. By (\ref{ss:FS}) and Lemma \ref{ss:sqfn} both directions give%
\[
\left\Vert \left(  \sum_{I}\left\vert \bigtriangleup_{I;\kappa}^{\mu,\eta
}f\right\vert ^{2}\right)  ^{\frac{1}{2}}\right\Vert _{L^{p}\left(
\mu\right)  }\approx\left\Vert \left(  \sum_{I}\beta_{I}^{2}\left\vert
I\right\vert _{\mu}^{-1}\mathbf{1}_{I}\right)  ^{\frac{1}{2}}\right\Vert
_{L^{p}\left(  \mu\right)  }\approx\left\Vert S_{\kappa,\eta}^{-1}f\right\Vert
_{L^{p}\left(  \mu\right)  }\approx\left\Vert f\right\Vert _{L^{p}\left(
\mu\right)  }.
\]
The middle equivalence in (3) is Lemma \ref{ss:sqfn}. For the last one, note
that $S_{\kappa,\eta}^{\ast}g=\sum_{I,a}\left\langle g,h_{I;\kappa}%
^{\mu,a,\eta}\right\rangle _{\mu}h_{I;\kappa}^{\mu,a}$ has Alpert coefficients
$\left\langle g,h_{I;\kappa}^{\mu,a,\eta}\right\rangle _{\mu}$, so Lemma
\ref{ss:sqfn} gives $\left\Vert S_{\kappa,\eta}^{\ast}g\right\Vert
_{L^{p}\left(  \mu\right)  }\approx\left\Vert \left(  \sum_{I,a}\left\vert
\left\langle g,h_{I;\kappa}^{\mu,a,\eta}\right\rangle _{\mu}\right\vert
^{2}\left\vert I\right\vert _{\mu}^{-1}\mathbf{1}_{I}\right)  ^{1/2}%
\right\Vert _{L^{p}\left(  \mu\right)  }$, while $\left\Vert \operatorname{Id}%
-S_{\kappa,\eta}^{\ast}\right\Vert _{L^{p}\left(  \mu\right)  \rightarrow
L^{p}\left(  \mu\right)  }\leq C_{p^{\prime}}\eta^{\gamma_{p^{\prime}}}%
\leq\frac{1}{2}$ gives $\left\Vert S_{\kappa,\eta}^{\ast}g\right\Vert
_{L^{p}\left(  \mu\right)  }\approx\left\Vert g\right\Vert _{L^{p}\left(
\mu\right)  }$. Part (4) is from \cite{RaSaWi}.
\end{proof}

Finally we record the pseudoprojection properties mentioned in the
Introduction. For $a\in\Gamma_{n}$ let $\bigtriangleup_{I;\kappa}^{\mu,\eta
,a}f\equiv\left\langle S_{\kappa,\eta}^{-1}f,h_{I;\kappa}^{\mu,a}\right\rangle
_{\mu}h_{I;\kappa}^{\mu,a,\eta}$, so that $\bigtriangleup_{I;\kappa}^{\mu
,\eta}=\sum_{a}\bigtriangleup_{I;\kappa}^{\mu,\eta,a}$.

\begin{lemma}
\label{smoothed proj}For $\eta\leq\eta_{0}$, $I\in\mathcal{D}$ and $a\in
\Gamma_{n}$,%
\[
\left(  \bigtriangleup_{I;\kappa}^{\mu,\eta,a}\right)  ^{2}=a_{I;\kappa}%
^{\mu,\eta,a}\bigtriangleup_{I;\kappa}^{\mu,\eta,a},\ \ \ \ \ a_{I;\kappa
}^{\mu,\eta,a}\equiv\left\langle S_{\kappa,\eta}^{-1}h_{I;\kappa}^{\mu,a,\eta
},h_{I;\kappa}^{\mu,a}\right\rangle _{\mu},\ \ \ \ \ \left\vert a_{I;\kappa
}^{\mu,\eta,a}-1\right\vert \leq C\eta^{\delta/2},
\]
and $\left(  \bigtriangleup_{I;\kappa}^{\mu,\eta,a}\right)  ^{\ast
}g=\left\langle g,h_{I;\kappa}^{\mu,a,\eta}\right\rangle _{\mu}\left(
S_{\kappa,\eta}^{-1}\right)  ^{\ast}h_{I;\kappa}^{\mu,a}$.
\end{lemma}

\begin{proof}
The identities are the computations in the proof of the corresponding lemma in
\cite{Saw13}, with $\left\langle \cdot,\cdot\right\rangle _{\mu}$ in place of
$\left\langle \cdot,\cdot\right\rangle $. For the estimate, $\left\vert
a_{I;\kappa}^{\mu,\eta,a}-1\right\vert \leq\left\vert \left\langle \left(
S_{\kappa,\eta}^{-1}-\operatorname{Id}\right)  h_{I;\kappa}^{\mu,a,\eta
},h_{I;\kappa}^{\mu,a}\right\rangle _{\mu}\right\vert +\left\vert \left\langle
d_{I}^{a},h_{I;\kappa}^{\mu,a}\right\rangle _{\mu}\right\vert \leq2C_{2}%
\eta^{\gamma_{2}}\left\Vert h_{I;\kappa}^{\mu,a,\eta}\right\Vert
_{L^{2}\left(  \mu\right)  }+C\eta^{\delta}$, and $\gamma_{2}=\delta/2$.
\end{proof}

\end{document}